\documentclass[preprint]{elsarticle}

\usepackage{amsthm}
\usepackage{amsmath}
\usepackage{subfig}
\usepackage{float}
\usepackage[section]{placeins}
\usepackage{booktabs}
\usepackage{multirow}
\usepackage{bbding}
\usepackage{dingbat}
\newtheorem{example}{Example}[section]
\newtheorem{theorem}{Theorem}[section]

\newtheorem{lemma}[theorem]{Lemma}

\newtheorem{remark}{Remark}[section]
\newtheorem{law}{Law}[section]
\newtheorem{Assumption}{Assumption}[section]
\usepackage{algorithm}
\usepackage{algpseudocode}
\theoremstyle{definition}
\usepackage[english]{babel}
\usepackage[utf8]{inputenc}
\newtheorem{definition}{Definition}[section]

\usepackage{comment}
\usepackage{enumitem}

\usepackage{tabularx}
\usepackage{caption}

\usepackage{amssymb}

\usepackage{todonotes}
\setuptodonotes{inline}
\usepackage{dune}

\usepackage{pgfplots}
\pgfplotsset{compat=1.9,legend style={font=\small}}
\usepgfplotslibrary{groupplots,dateplot}
\usetikzlibrary{patterns,shapes.arrows,shapes.geometric,plotmarks}

\usepackage{makecell}

\usepackage{lineno}

\DeclareRobustCommand{\hexagonsym}{\mathord{\tikz[baseline, line width=0.4pt]
  \draw[shift={(0,0.8ex)}] (0:0.95ex) \foreach \a in {60,120,...,300} {-- (\a:0.95ex)} -- cycle;}}

\def\norm#1{\|#1\|}

\newcommand{\grid}{{\mathcal{T}_h}}
\newcommand{\entity}{E}
\newcommand{\elem}{\entity}

\newcommand{\isec}{e}

\newcommand{\RRR}{\mathbb{R}}

\newcommand{\node}[0]{\mathbf{\nu}}
\newcommand{\R}{\RRR}

\newcommand{\vect}[1]{\boldsymbol{#1}}

\newcommand{\ics}{\vect{x}}

\newcommand{\redpol}{\alpha}

\newcommand{\pf}[0]{\psi}

\newcommand{\mb}[1]{\boldsymbol{#1}}

\newcommand{\ome}[0]{\Omega}

\newcommand{\mbx}[0]{\mb{x}}

\newcommand{\mby}[0]{\mb{y}}

\newcommand{\Po}[0]{\mathbb{P}}

\newcommand{\innerProd}[2]{\left\langle #1, #2\right\rangle}
\newcommand{\innerProdSmall}[2]{\langle #1, #2\rangle}
\newcommand{\Cn}[0]{\mathrm{Cn}}
\newcommand{\Pe}[0]{\mathrm{Pe}}
\newcommand{\We}[0]{\mathrm{We}}

\newcommand{\funcSpace}[0]{V}

\usepackage{xcolor}
\usepackage{hyperref}
\usepackage{xurl}
\definecolor{hrefcolor}{rgb}{0.0,0.0,0.8}
\newcommand{\linkcolor}{hrefcolor}

\hypersetup{pdftitle={Degenerate and logarithmic Cahn--Hilliard Equation Virtual Elements Method},
            pdfborderstyle={/S/U/W 1},
            linkbordercolor=\linkcolor,
            urlbordercolor=\linkcolor,
            citebordercolor=\linkcolor,
            runbordercolor=\linkcolor,
            menubordercolor=\linkcolor,
            filebordercolor=\linkcolor,
            runcolor=\linkcolor}

\journal{Computers \& Mathematics with Applications}

\begin{document}

\begin{frontmatter}

\title{Removable Singularities for an $H^2$-conforming Formulation of the Cahn--Hilliard Equation Using the Virtual Element Method}


\author[UoW]{Andreas Dedner}
\ead{A.S.Dedner@warwick.ac.uk}
\author[LU]{Jimmy Kornelije Gunnarsson\corref{cor1}}
\ead{jimmy\_kornelije.gunnarsson@math.lu.se}
\author[LU]{Robert Kl\"ofkorn}
\ead{robertk@math.lu.se}
  \cortext[cor1]{Corresponding author: Jimmy Kornelije Gunnarsson}

\affiliation[LU]{organization={Center for Mathematical Sciences, Lund University},
            addressline={Box 117},
            city={Lund},
            postcode={22100},
            country={Sweden}}
\affiliation[UoW]{organization = {Mathematics Institute, University of Warwick},
addressline={CV4},
postcode={7AL},
city = {Coventry},
country = {United Kingdom},
}


\begin{abstract}
We present a $H^2$-conforming virtual element method for the Cahn--Hilliard
equation with degenerate mobility and logarithmic potential on general polygonal
meshes. Starting from the strong form, we derive a primal weak formulation in
which the variable mobility gives rise to an additional cubic term, and this
pairing allows the removal of singularities otherwise present in the logarithmic
formulation. We show that the discrete forms are bounded uniformly, that the
fourth-order form is stable, that a G\aa rding-type inequality holds
unconditionally after convex splitting, and that the forms depend Lipschitz
continuously on piece-wise polynomial forms, under a uniform $L^\infty$-bound on
the discrete solution. The fully discrete scheme conserves mass exactly, while
energy dissipation is numerically observed. Numerical experiments on
quadrilateral, triangular and Voronoi meshes confirm the expected convergence
rates and illustrate structure-preservation in typical parameter spaces.
\end{abstract}


\end{frontmatter}
\enlargethispage{-2\baselineskip}
\section{Introduction}
We begin by setting up the format to use the Cahn--Hilliard equation (CHE) with
degenerate mobility and logarithmic
potential~\cite{Cahn:1961,Cahn_Elliott_Novick-Cohen_1996}. Let $\Omega \subset
\R^d$, $d \in \{2,3\}$, be a bounded Lipschitz domain. For a phase field $\pf:
\Omega \to [-1,1]$ we consider the Ginzburg--Landau free energy via an Lyapunov
functional~\cite{CH:1958}:
\begin{equation}\label{eq:Lyapunov}
  \mathcal{E}[\pf] = \frac{\We}{\Cn} \int_\ome \left(\frac{\Cn^2}{2} |\nabla \pf|^2 + W(\pf)\right) \, d\ics,
\end{equation}
where $\We > 0$ is the Weber number, $0 < \Cn \ll 1$ is the Cahn number, and $W$
is a double-well potential. We consider here the logarithmic
potential~\cite{Copetti:1992}
\begin{equation}
  W_{\log}(\pf) = \frac{\theta}{2}\big((1 + \pf)\log(1 + \pf) + (1 - \pf)\log(1 - \pf)\big) + \frac{\theta_c}{2}(1 - \pf^2),
\end{equation}
with parameters $\theta_c \geq \theta > 0$. The $H^{-1}$ gradient flow of the energy in
Eq.~\eqref{eq:Lyapunov} on the time interval $I_T = [0,T]$, $T > 0$, with
$\ome_T := \ome \times I_T$, is the CHE~\cite{CH:1958,Elliott2:1989}:
\begin{align}
  \partial_t \pf &= \nabla \cdot \left(\frac{M(\pf)}{\Pe} \nabla \delta_\pf \mathcal{E}[\pf]\right), & \frac{\Cn}{\We} \delta_\pf \mathcal{E}[\pf] &= W'(\pf) - \Cn^2 \Delta \pf, \label{eq:directional} \\
  \partial_{\mb{n}} \pf|_{\partial \ome} &= 0, & \partial_{\mb{n}} \delta_\pf \mathcal{E}[\pf]|_{\partial \ome} &= 0, \label{eq:boundary}
\end{align}
where $\Pe > 0$ is the P\'eclet number, $\delta_\pf$ denotes the variational
derivative, and $M(\pf) = (1 - \pf^2)^\kappa$, $\kappa \in \mathbb{R}_{>0}$, is a
degenerate mobility of order $\kappa$~\cite{Cahn_Elliott_Novick-Cohen_1996,Elliott:2000}, while for simplicity we consider $\kappa \in \mathbb{Z}^+$.
Choosing $\Pe = \We/\Cn$ removes the prefactor, and the
CHE takes the strong form
\begin{equation}\label{eq:cch}
  \partial_t \pf = \nabla \cdot \big(M(\pf) \nabla(W'(\pf) - \Cn^2 \Delta \pf )\big).
\end{equation}
When it comes to a weak formulation of Eq.~\eqref{eq:cch} standard $H^1$
methods, such as the finite element method (FEM), tend to re-write it in a mixed
form by introducing the chemical potential $\mu := W'(\pf) - \Cn^2 \Delta \pf$
as an additional unknown~\cite{Elliott:1989}. The resulting second-order system
requires only $H^1$-regularity~\cite{Elliott:1989}, so that the biharmonic
$\Delta^2$ never has to be weakly considered. This mixed formulation was
subsequently extended to the logarithmic potential~\cite{Copetti:1992} and to
degenerate mobilities~\cite{Barrett:1999}, see also~\cite{Elliott:2000,Dai:2015}
for the corresponding existence theory, and it is the standard choice for finite
element method (FEM) discretizations of the CHE~\cite{Abels:2012,Acosta:2021}
and references therein. However, for the implementation, the mixed formulations
still requires a convenient way to tackle the singularity as $|\pf| \to 1^-$
provided by the term $\log(1 \pm \pf)$ from $W'(\pf)$, which only recently has
been made practical~\cite{Chen:2019}. As a consequence, mixed formulation
methods instead use a polynomial approximation $W_{\mathrm{poly}} := 1/4(1 - \pf^2)^2$, but at the cost that such
procedures do not satisfy a strong boundedness result except for very carefully
designed discontinous galerkin schemes~\cite{Gunnarsson:2026,Gunnarsson:2026b,
Gunnarsson:2026c,Acosta:2021} for it to hold on the discrete level. However,
structually from Eq.~\eqref{eq:cch} we have for $\pf \in
C^{4}(\ome)$ and $|\pf| < 1$ that the problematic term
\begin{equation}\label{eq:problem}
   M(\pf) \nabla W'(\pf) = (\theta(1 - \pf^2)^{\kappa - 1} - \theta_c(1 - \pf^2)^\kappa)\nabla \pf,
\end{equation}
simplifies is a polynomial of order $2\kappa$ in $\pf$, and thus, the singularity of $W''$ is
removable. In contrast, using $W_{\mathrm{poly}}$ instead gives a polynomial of order $2\kappa + 2$ in $\pf$. This simplification motivates the use of a primal formulation for discrete methods
that are $H^2$-conforming as the term $\nabla \cdot (M(\pf) \nabla \Delta
\pf)$ requires a weak treatment of the biharmonic $\Delta^2$. \par \par The
virtual element method (VEM)~\cite{BeiraoDaVeiga:2013,Ahmad:2013} provides a
flexible way to construct spaces on general polygonal meshes both in the
non-conforming (NC)~\cite{Antonietti:2018} and conforming
(C)~\cite{Antonietti:2020} context to treat the biharmonic operator
$\Delta^2$\cite{Antonietti:2018,Antonietti:2020}. $C^1$-conforming ($C^1$-C)
virtual elements for plate bending problems were introduced
in~\cite{BrezziMarini:2013,Chinosi:2016}, extended to arbitrary regularity
in~\cite{BeiraoDaVeiga:2014}, and to polyhedral meshes
in~\cite{BeiraoDaVeiga:2020}. NC Morley-type virtual elements, which generalize
the classical Morley element~\cite{Morley:1968} to polygons, were developed
in~\cite{Zhao:2016,Antonietti:2018,Zhao:2018}, and robust NC virtual elements
for general fourth-order problems with varying coefficients
in~\cite{Dedner:2022}. For the CHE with constant mobility, $M(\pf) = 1$, a
$C^1$-C VEM was proposed in~\cite{Antonietti:2016} and a higher-order NC VEM
in~\cite{Dedner:2024}. Applications of the $C^1$-C VEM were also presented
in~\cite{Silgado:2026} which has in particular been used to tackle surface
tension problems in the Cahn--Hilliard--Navier--Stokes system. A mixed
formulation was also proposed in~\cite{Liu:2019}. On triangular meshes, the
Morley element was already analysed for the CHE in~\cite{ElliottFrench:1989}. In
particular for~\cite{Antonietti:2016}, the primal fourth-order weak formulation
is obtained by integration by parts together with a careful treatment of the
boundary terms on $\partial\ome$. A $C^1$-C discretization of the primal form of
the CHE with degenerate mobility and logarithmic potential was presented
in~\cite{Gomez:2008} using isogeometric analysis, for periodic boundary
conditions on rectangular domains and without numerical analysis, and a
comparison between isogeometric and mixed form was performed
in~\cite{Kastner:2016}. To the best of our knowledge, however, neither $C^1$-C
nor NC using VEM have been applied to the CHE with degenerate mobility or in the
logarithmic potential setting -- despite the importance of such
settings~\cite{Cahn:1961}. The difficulty lies in the additional terms that a
variable mobility introduces into the primal weak form. In this work we derive a
primal formulation that accommodates these terms without giving up the
$H^2$-regularity, such as in the mixed form CHE and discretize it with $C^1$-C
virtual element spaces (VES). The formulation is stated in terms of Hessian
forms, which would also be the appropriate starting point for NC spaces; this
extension is, however, not pursued here as it closely follows our derivation and
also combining those in~\cite{Dedner:2024}.
\subsection{Outlook}
In Sec.~\ref{sec:weakForm} we begin by deriving the \textit{regularized} weak
formulation of the problem and some assumptions needed to turn the degenerate
and singular problem, into a Lipschitz continuous one
in~\ref{sec:regularization} thanks to regularization. We then introduce the VES
in~\ref{sec:vem}, and then how its operators are used for the spatial
discretization in~\ref{sec:disc}. Finally, we present the fully discrete scheme
in~\ref{sec:fullyDiscrete} and provide numerical experiments
in~\ref{sec:numerics}. \section{Weak formulation}\label{sec:weakForm} We first
introduce the notation used throughout the text in Sec.~\ref{sec:notation}, then
derive the primal weak form in~Sec.\ref{sec:primal}. From which, we deduce some
regularization in Sec.~\ref{sec:regularization} which will be of usage for the
stability analysis later in Sec.~\ref{sec:bounded}. We then complete the weak
formulation in Sec.~\ref{sec:cwf}. We also aid by providing some assumptions
needed for the theory.

\subsection{Notation}\label{sec:notation}
For a measurable subdomain $\tilde{\Omega} \subseteq \Omega$ we introduce the
inner products
\begin{align}
  \innerProdSmall{\varphi}{\phi}_{\tilde{\Omega}} &:= \int_{\tilde{\Omega}} \varphi \phi \, d\ics, \qquad \varphi, \phi \in L^2(\tilde{\Omega}), \label{eq:l2} \\
  \innerProdSmall{\nabla \varphi}{\nabla \phi}_{\tilde{\Omega}} &:= \int_{\tilde{\Omega}} \nabla \varphi \cdot \nabla \phi \, d\ics, \qquad \varphi, \phi \in H^1(\tilde{\Omega}), \label{eq:h1} \\
  \innerProdSmall{\nabla^2 \varphi}{\nabla^2 \phi}_{\tilde{\Omega}} &:= \int_{\tilde{\Omega}} \nabla^2 \varphi : \nabla^2 \phi \, d\ics, \qquad \varphi, \phi \in H^2(\tilde{\Omega}), \label{eq:h2} \\
  \innerProdSmall{\Delta \varphi}{\Delta \phi}_{\tilde{\Omega}} &:= \int_{\tilde{\Omega}} \Delta \varphi \, \Delta \phi \, d\ics, \qquad \varphi, \phi \in H^2(\tilde{\Omega}). \label{eq:laplacian-inner-product}
\end{align}
Here, $\nabla^2$ denotes the Hessian, $\cdot$ the Euclidean inner product,
and $:$ the Frobenius inner product given by
\begin{equation}
  \nabla \varphi \cdot \nabla \phi = \sum_{i = 1}^d \partial_{\mbx_i} \varphi \partial_{\mbx_i} \phi, \quad \nabla^2 \varphi :\nabla^2 \phi = \sum_{i,j=1}^d (\partial_{\mbx_i} \partial_{\mbx_j} \varphi) (\partial_{\mbx_i} \partial_{\mbx_j} \phi).
\end{equation}
The same notation $\innerProdSmall{\cdot}{\cdot}$ is used for vector- and
matrix-valued arguments with and likewise also the domain. The subscript is
omitted when $\tilde\Omega = \Omega$. The Hessian and Laplacian pairings differ
in general, and this distinction becomes important in Section~\ref{sec:primal}.
For $1 \leq p < \infty$, we define
\begin{equation}
  \begin{aligned}
    L^p(\tilde{\Omega}) &:= \{\varphi : \tilde{\Omega} \to \R \mid \varphi \text{ measurable},
     \int_{\tilde{\Omega}} |\varphi|^p \, d\ics < \infty\}, \\ \norm{\varphi}_{L^p(\tilde{\Omega})}^p &:= \int_{\tilde{\Omega}} |\varphi|^p \, d\ics,
  \end{aligned}
\end{equation}
and the space of essentially bounded functions
\begin{equation}
  \begin{aligned}
    L^\infty(\tilde{\Omega}) &:= \{\varphi : \tilde{\Omega} \to \R \mid \varphi \text{ measurable and essentially bounded}\},\\
    \norm{\varphi}_{L^\infty(\tilde{\Omega})} &:= \operatorname*{ess\,sup}_{\ics \in \tilde{\Omega}} |\varphi(\ics)|.
  \end{aligned}
\end{equation}
For integers $q \geq 0$ and $1 \leq p < \infty$, the Sobolev space
$W^{q,p}(\tilde{\Omega})$ and its norm are
\begin{equation}
  \begin{aligned}
    W^{q,p}(\tilde{\Omega}) &:= \{\varphi \in L^p(\tilde{\Omega}) : D^{\mb{\alpha}}\varphi \in L^p(\tilde{\Omega}),\ |\mb{\alpha}|\leq q\},\\
    \norm{\varphi}_{W^{q,p}(\tilde{\Omega})}^p &:= \sum_{|\mb{\alpha}| \leq q} \norm{D^{\mb{\alpha}}\varphi}_{L^p(\tilde{\Omega})}^p,
  \end{aligned}
\end{equation}
where $\mb{\alpha} = (\alpha_1,\ldots,\alpha_d) \in \mathbb{N}_0^d$ is a
multi-index, $|\mb{\alpha}| = \sum_{j=1}^d \alpha_j$, and $D^{\mb{\alpha}}$
denotes the corresponding weak derivative. For $p=\infty$ we use the norm
$\norm{\varphi}_{W^{q,\infty}(\tilde{\Omega})} := \max_{|\mb{\alpha}|\leq
q}\norm{D^{\mb{\alpha}}\varphi}_{L^\infty(\tilde{\Omega})}$. For brevity, we
follow standard notation and write $H^q(\tilde{\Omega}) :=
W^{q,2}(\tilde{\Omega})$, while also introducing the semi-norm for $\varphi \in H^q(\tilde{\Omega})$,
\begin{equation}
  |\varphi|^2_{H^j(\tilde{\Omega})} = \sum_{|\mb{\alpha}| = j} \norm{D^{\mb{\alpha}}\varphi}^2_{L^2(\tilde{\Omega})}, \quad 0 \leq j \leq q,
\end{equation}
with the convention $|\varphi|_{H^0(\tilde{\Omega})} =
\norm{\varphi}_{L^2(\tilde{\Omega})}$, since $D^{\mb{0}}$ is the identity.
\begin{Assumption}[Domain regularity]\label{asm:domain}
The domain $\ome$ satisfies the following:
\begin{enumerate}[label=(O\arabic*)]
  \item $\ome$ is a polygon with Lipschitz boundary $\partial \ome$, \label{asm:domainLipschitz}
  \item $\dim(\ome) = 2$. \label{asm:domain2D}
\end{enumerate}
For simplicity in Sec.~\ref{sec:numerics} we further only use that $\ome$ is a square.
\end{Assumption}
In particular following Assumption~\ref{asm:domainLipschitz}, $\ome$ has an outward unit normal $\mb{n}$ and tangent $\mb{\tau}$ almost everywhere on
$\partial\ome$. We denote the subspace of
$H^2(\ome)$ with homogeneous Neumann trace by
\begin{equation}
  H^2_N(\ome) := \{\varphi \in H^2(\ome) : \partial_{\mb{n}} \varphi = 0 \text{ on } \partial\ome\}.
\end{equation}

We recall the H\"older inequality~\cite{Brezis:2010}, namely, if
$p_1,\ldots,p_n\in[1,\infty]$ satisfy $\sum_{j=1}^n p_j^{-1} = 1$ and
$\varphi_j\in L^{p_j}(\tilde\Omega)$, then
\begin{equation}\label{eq:holder}
  \int_{\tilde\Omega} \Big|\prod_{j=1}^n \varphi_j\Big| \, d\ics \leq \prod_{j=1}^n \norm{\varphi_j}_{L^{p_j}(\tilde\Omega)}.
\end{equation}
The same inequality holds for finite
sums. For instance, for $a_{j,\elem} \in \R$ indexed by $\elem\in\grid$ of a mesh $\grid$ (see Sec.~\ref{sec:mesh}), we have:
\begin{equation}\label{eq:holderDiscrete}
  \sum_{\elem\in\grid} \Big|\prod_{j=1}^n a_{j,\elem}\Big| \leq \prod_{j=1}^n \Big(\sum_{\elem\in\grid}|a_{j,\elem}|^{p_j}\Big)^{1/p_j},
\end{equation}
with the usual modification for $p_j=\infty$. Further, we use the Sobolev
embeddings~\cite[Theorem 4.12]{AdamsFournier:2003}, see
also~\cite[Theorems 9.9 and 9.12, Corollary 9.14]{Brezis:2010}
and~\cite{Brenner:2002}, which hold since $\ome$ is a bounded Lipschitz domain by
Assumption~\ref{asm:domain}. For $k \in \mathbb{N}$ and $q \in [1,\infty)$ with
$kq < d$, let
\begin{equation}\label{eq:sobolevConjugate}
  q^* := \frac{dq}{d - kq}
\end{equation}
denote the Sobolev conjugate. Then
\begin{equation}\label{eq:sobolevGeneral}
  W^{k,q}(\ome) \hookrightarrow
  \begin{cases}
    L^p(\ome), \quad p \in [1, q^*], & kq < d, \\
    L^p(\ome), \quad p \in [1, \infty), & kq = d, \\
    C^0(\bar\ome), & kq > d,
  \end{cases}
\end{equation}
with $\bar \ome := \ome \cup \partial \ome$. For $H^1(\ome) = W^{1,2}(\ome)$ we
have $kq = 2$, so that $q^* = 6$ for $d = 3$, while $d = 2$ is the borderline
case $kq = d$ without a conjugate. For $H^2(\ome)$ we have $kq = 4 > d$ for $d
\leq 3$. Hence, for $p \in [1,\infty)$ and $d = 2$ which we have with
Assumption~\ref{asm:domain2D}, then there exists a constant $C_S = C_S(\ome,p) >
0$ such that the continuous embeddings
\begin{equation}\label{eq:sobolevEmbeddings}
  H^1(\ome) \hookrightarrow L^p(\ome), \qquad H^2(\ome) \hookrightarrow W^{1,p}(\ome), \qquad H^2(\ome) \hookrightarrow C^0(\bar\ome)
\end{equation}
hold with
\begin{equation}\label{eq:sobolev}
\begin{aligned}
  \norm{\varphi}_{L^p(\ome)} &\leq C_S\norm{\varphi}_{H^1(\ome)} && \forall \varphi \in H^1(\ome), \\
  \norm{\varphi}_{W^{1,p}(\ome)} &\leq C_S\norm{\varphi}_{H^2(\ome)}, \quad
  \norm{\varphi}_{L^\infty(\ome)} \leq C_S\norm{\varphi}_{H^2(\ome)} && \forall \varphi \in H^2(\ome).
\end{aligned}
\end{equation}
The second embedding follows from the first applied to $\varphi \in H^1(\ome)$
and to each component of $\nabla\varphi \in [H^1(\ome)]^d$. The third follows
from Morrey's inequality~\cite[Theorem 4.12]{AdamsFournier:2003} (see also ~\cite[Theorem 9.12 and Corollary 9.14]{Brezis:2010}):
for $q > d$,
\begin{equation}\label{eq:morrey}
  W^{1,q}(\ome) \hookrightarrow C^{0,1-d/q}(\bar\ome), \qquad \norm{\varphi}_{L^\infty(\ome)} \leq C \norm{\varphi}_{W^{1,q}(\ome)},
\end{equation}
which, combined with the second embedding for some $q \in (2, \infty)$ when $d =
2$, gives $\norm{\varphi}_{L^\infty(\ome)} \leq C
\norm{\varphi}_{W^{1,q}(\ome)} \leq C \norm{\varphi}_{H^2(\ome)}$. In particular,
$H^1(\ome) \hookrightarrow L^4(\ome)$ and $H^2(\ome) \hookrightarrow
W^{1,4}(\ome)$ for $d \leq 3$. \par
\subsubsection{Mesh construct}\label{sec:mesh}
Let $\grid$ be a mesh formed from a tessellation of $\Omega$ into
non-overlapping elements $\elem$ with outwards facing normal $\mb{n}_\elem$ and
counter-clockwise tangent $\mb{\tau}_\elem$. When context is clear, we surpress
this subscript. We denote by $\mathcal{F}_h$ the set of intersections, by
$\mathcal{F}_h^\partial := \{e \in \mathcal{F}_h : e \subset \partial\Omega\}$
the boundary intersections and by $\mathcal{F}_h^i := \mathcal{F}_h \setminus
\mathcal{F}_h^\partial$ the interior intersections. Further, $\mathcal{V}_h$
denotes the set of mesh vertices and $\mathcal{V}_h^i$ the subset of interior
vertices. For each element $\elem \in \grid$ we define its diameter
\begin{equation}\label{eq:hlocal}
  h_\elem := \mathrm{diam}(\elem) = \max_{\mbx, \mby \in \elem} |\mbx - \mby|,
\end{equation}
as the mesh width,
and the global mesh size
\begin{equation}\label{eq:hglobal}
h := \max_{\elem \in \grid} h_\elem.
\end{equation}
Since the
polynomial projections introduced in Section~\ref{sec:vem} act element-wise, we
also use the broken space $H^2(\grid) := \{\varphi \in L^2(\ome) :
\varphi|_\elem \in H^2(\elem)\ \forall \elem \in \grid\}$, together with the
element-wise (broken) operator $\nabla_h$, defined by $(\nabla_h \varphi)|_\elem
:= \nabla(\varphi|_\elem)$. For $\varphi \in H^2(\ome)$ $\nabla$ coincides with its
global counterpart. We further note that the gradient $\nabla$ is also
understood in the weak sense throughout.
\begin{Assumption}[Mesh regularity]\label{asm:mesh} We follow here the steps
 of~\cite[Assumption 2.1]{Antonietti:2016} and assume that there exist two
 constants  $c_1, c_2 \in \R_{>0}$, independent of $h$ and $\elem$ such that the following holds:
 \begin{enumerate}[label=(M\arabic*)]
 \item for every element $\elem \in \grid$ the element $\elem$ is star-shaped with
 respect to a ball $B_\elem(x,\rho)$ centered at the barycenter of $\elem$, with radius $\rho \geq c_2 h_\elem$. \item the length
 of every intersection $e \in \partial \elem$ satisfies $|e| \geq c_1 h_\elem$.
 \end{enumerate}
 We denote by $\gamma := \min\{c_1, c_2\}$ the mesh regularity parameter.
\end{Assumption}
\subsection{Primal weak formulation}\label{sec:primal}
\begin{Assumption}[Regularity]\label{asm:regularity}
For the sake of simplicity, we assume that $\pf \in L^\infty(I_T;H^1(\ome)) \cap L^2(I_T;H_N^2(\ome)) \cap C(I_T; L^2(\ome))$ and $\partial_t \pf \in L^2(I_T;(H^1(\ome))')$ following~\cite[Theorem 1]{Elliott:2000}.
\end{Assumption}
Assumption.~\ref{asm:regularity} is in place to rationalize the final part of
our weak resolution, while initial steps  require $\pf \in L^2(I_T; H^4(\ome))$
only to make sense of the biharmonic $\Delta^2$. We derive the weak form of
Eq.~\eqref{eq:cch} step by step, since the choice of the discrete space
$\funcSpace_h^\ell$ depends on the regularity it requires. With $v \in H^2_N(\ome)$ and $\mu \in H_N^1(\ome)$ we get
\begin{equation}\label{eq:weakSemi}
  \innerProdSmall{\partial_t \pf}{v} = \innerProdSmall{\nabla \cdot (M(\pf) \nabla \mu )}{v} = - \innerProdSmall{M(\pf) \nabla \mu}{\nabla v},
\end{equation}
such that, algebraically:
\begin{equation}
\innerProdSmall{\nabla\mu}{\nabla v} = \innerProdSmall{W''(\pf)\nabla\pf - \Cn^2 \nabla\Delta\pf}{\nabla v}.
\end{equation}
We simplify the 3rd order term
$\innerProdSmall{\nabla\Delta\pf}{M(\pf)\nabla v}$ by parts.
We present two common forms: \par \emph{Laplacian form.}
Integrating by parts once and using $\partial_{\mb{n}} v|_{\partial\ome} = 0$
gives
\begin{equation}\label{eq:chemicalSimp}
  \innerProdSmall{M(\pf)\nabla \mu}{\nabla v} = \innerProdSmall{M(\pf) W''(\pf) \nabla \pf }{\nabla v} + \Cn^2 \innerProdSmall{\Delta \pf }{\nabla \cdot (M(\pf) \nabla v)},
\end{equation}
wherein weakly:
\begin{equation}\label{eq:chain}
  \innerProdSmall{\Delta \pf}{\nabla \cdot (M(\pf) \nabla v)} = \innerProdSmall{\Delta \pf}{M'(\pf) \nabla \pf \cdot \nabla v + M(\pf) \Delta v}.
\end{equation}

\emph{Hessian form.} Alternatively, we write $\nabla\Delta\pf = \nabla\cdot\nabla^2\pf$
and integrate by parts to obtain
\begin{equation}\label{eq:hessianIBP}
  \begin{aligned}
  -\innerProdSmall{\nabla\Delta\pf}{M(\pf)\nabla v}
  &= \innerProdSmall{M(\pf)\nabla^2\pf}{\nabla^2 v} + \innerProdSmall{M'(\pf)\nabla^2\pf\,\nabla\pf}{\nabla v} \\
  &\quad - \int_{\partial\ome} M(\pf)\,(\nabla^2\pf\,\mb{n})\cdot\nabla v \, ds,
  \end{aligned}
\end{equation}
where we used $\nabla(M(\pf)\nabla v) = M(\pf)\nabla^2 v + M'(\pf)\,\nabla v
\otimes \nabla\pf$. On a polygonal domain $\ome$ from Assumption~\ref{asm:domainLipschitz} the boundary term
vanishes, as $\nabla v = (\partial_s
v)\,\mb{\tau}$, with $(\nabla^2\pf\,\mb{n})\cdot\mb{\tau}
= \partial_s(\partial_{\mb{n}}\pf)|_{\partial \ome} = 0$ thanks to Eq.~\eqref{eq:boundary}$_{1}$.
\begin{remark}[Removable singularity]\label{rem:singularity}
For $W = W_{\log}$ and $M(\pf) = (1 - \pf^2)^\kappa$, the product $M(\pf)W''(\pf)$ in
Eq.~\eqref{eq:chemicalSimp} reads
\begin{equation}
  M(\pf)W''_{\log}(\pf) = (1 - \pf^2)^{\kappa - 1}\big(\theta - \theta_c(1 - \pf^2)\big),
\end{equation}
as also discussed in Eq.~\eqref{eq:problem}. For
$|\pf|>1$, $W_{\log}(\pf)$ is neither defined nor physical~\cite{Elliott:2000}, so an
$L^\infty$-bound alone does not suffice in these contexts.
\end{remark}
\subsection{Regularization}\label{sec:regularization} As a consequence of
Remark~\ref{rem:singularity} special care is needed for numerical
implementations if pure degeneracy $M \to 0$ is undesirable. However,
regularized degeneracy could add back the singularities. To avoid both the
singularity of the logarithmic potential and a degenerate mobility, we
regularize the potential and the mobility together. For
$\delta_W\in(0,\frac{1}{2})$ following~\cite{Chen:2019} we consider the
regularized logarithmic potential with
\begin{equation}
  W'_{\log, \delta_W} (\pf) = \frac{\theta}{2} (\log_{\delta_W}(1 + \pf) - \log_{\delta_W}(1 - \pf)) - \theta_c \pf,
\end{equation}
where
\begin{equation}\label{eq:logdelta}
  \log_{\delta_W}(x) = \begin{cases}
    \log(x), & x > \delta_W,\\
    \log(\delta_W) + (x - \delta_W)/\delta_W, & x \leq \delta_W.
  \end{cases}
\end{equation}
By construction $\log_{\delta_W}$ is continuous and piecewise differentiable, so that
\begin{equation}
  W''_{\log, \delta_W}(\pf) = \frac{\theta}{2}\left(\frac{1}{\max(1 + \pf, \delta_W)} + \frac{1}{\max(1 - \pf, \delta_W)}\right) - \theta_c.
\end{equation}
Likewise, for $\delta \leq \delta_W$ we replace the mobility $M$ by
\begin{equation}\label{eq:mobilityDelta}
  M_\delta(\pf) = \big(m_\delta(1 + \pf)\, m_\delta(1 - \pf)\big)^\kappa,
\end{equation}
using the $C^{1}(\R)$ transition
\begin{equation}\label{eq:mdelta}
  m_\delta(\pf) = \begin{cases}
    \pf, & \pf \geq \delta,\\
    \frac{\delta}{2} + \frac{\pf^2}{2\delta}, & 0 \leq \pf < \delta,\\
    \frac{\delta}{2}, & \pf < 0,
  \end{cases} \qquad
  m'_\delta(\pf) = \begin{cases}
    1, & \pf \geq \delta,\\
    \frac{\pf}{\delta}, & 0 \leq \pf < \delta,\\
    0, & \pf < 0,
  \end{cases}
\end{equation}
such that $m_\delta$ is a quadratic $C^1$-transition between $\pf$ and the constant $\delta/2$, i.e.,
$m_\delta \in C^{1,1}(\R)$ with $\delta/2 \leq m_\delta$, $0 \leq m_\delta' \leq
1$, and $|m_\delta''| \leq \delta^{-1}$ a.e. Moreover, since the base in Eq.~\eqref{eq:mobilityDelta} is
bounded away from zero, $M_\delta \in C^{1,1}_{\mathrm{loc}}(\R)$ for every
$\kappa \geq 1$ with
\begin{equation}
  M_\delta'(\pf) = \kappa \big(m_\delta(1 + \pf)\, m_\delta(1 - \pf)\big)^{\kappa-1} \big(m_\delta'(1+\pf)\, m_\delta(1-\pf) - m_\delta(1+\pf)\, m_\delta'(1-\pf)\big),
\end{equation}
so that the chain rule in Eqs.~\eqref{eq:chain}--\eqref{eq:hessianIBP} holds
 and $M_\delta'$ is Lipschitz continuous on bounded sets. In
contrast, the simpler cut-off $M_\delta(\pf) = \max\{M(\pf), \delta\}$, as
studied in~\cite{Gunnarsson:2026,Gunnarsson:2026b,Gunnarsson:2026c}, yields a
discontinuous derivative $M_\delta'$. If $\pf \in L^\infty(\ome)$, the product
$M_\delta(\pf) W''_{\log, \delta_W}(\pf)$ is bounded for any $\kappa \geq 1$ and
$\delta , \delta_W \in (0,1)$.
\begin{Assumption}[$\delta$-$\delta_W$ co-dependency]\label{asm:delta} For
algebraic simplicity, we assumpe that $\delta_W \in (0, 10^{-3}]$ and $\delta
\in (0, \delta_W]$ are fixed. In particular this gives the estimate
\begin{equation}\label{eq:estidelta}
  \frac{m_\delta(1 \pm \pf)}{\max(1 \pm \pf, \delta_W)} \leq 1, \quad \forall \pf \in \R.
\end{equation}
\end{Assumption}
\subsection{Regularized weak form}\label{sec:cwf}
From here on we work with the regularized potential and mobility of
Sec.~\ref{sec:regularization}, i.e., $M$ is replaced by $M_\delta$ and, for the
logarithmic potential, $W_{\log}$ by $W_{\log,\delta_W}$. Writing $W_{\delta_W}$
for either $W_{\log,\delta_W}$, we define the
mobility-dependent weights
\begin{equation}\label{eq:weights}
  \rho_1(\pf) := M_\delta(\pf)W_{\delta_W}''(\pf), \quad \rho_2(\pf) := \Cn^2 M_\delta'(\pf), \quad \rho_3(\pf) := \Cn^2 M_\delta(\pf),
\end{equation}
where $\rho_2=0$ if $M'(x) = 0$ a.e. for $x \in \R$, which was studied
in~\cite{Dedner:2024,Antonietti:2016}. The three contributions to the regularized weak form
are
\begin{align}
  a_1(\pf;v) &:= \innerProdSmall{\rho_1(\pf)\nabla \pf}{\nabla v}, \label{eq:a1}\\
  a_2(\pf;v) &:= \innerProdSmall{\rho_2(\pf)\,\nabla^2 \pf\,\nabla \pf}{\nabla v}, \label{eq:a2}\\
  a_3(\pf;v) &:= \innerProdSmall{\rho_3(\pf)\nabla^2 \pf}{\nabla^2 v}, \label{eq:a3}
\end{align}
which are defined for $\pf, v \in H^2(\ome)$ with $\rho_i(\pf) \in
L^\infty(\ome)$, By
Eqs.~\eqref{eq:weakSemi}--\eqref{eq:hessianIBP}, with $M$ and $W$ replaced by
$M_\delta$ and $W_{\delta_W}$ the regularized weak problem of Eq.~\eqref{eq:cch} is to find $\pf$  such that:
\begin{equation}\label{eq:continuous}
  \innerProdSmall{\partial_t \pf}{v} + a_1(\pf;v) + a_2(\pf;v) + a_3(\pf;v) = 0 \qquad \forall v \in H^2_N(\ome).
\end{equation}
Using the Laplacian form in Eqs.~\eqref{eq:chemicalSimp}--\eqref{eq:chain} instead
yields the equivalent equation for $\psi \in H^2_N(\ome)$ with $a_2$ and $a_3$ replaced by
\begin{equation}\label{eq:laplaceForms}
  a_2^\Delta(\pf;v) := \innerProdSmall{\rho_2(\pf)\,\Delta \pf\,\nabla \pf}{\nabla v}, \qquad
  a_3^\Delta(\pf;v) := \innerProdSmall{\rho_3(\pf)\Delta \pf}{\Delta v}.
\end{equation}
For $\pf$ as above, $\ome$ satisfying Assumption~\ref{asm:domainLipschitz}, and $v\in H^2_N(\ome)$ then the sums
$a_2 + a_3$ and $a_2^\Delta + a_3^\Delta$ coincide, since both equal
$-\Cn^2\innerProdSmall{\nabla\Delta\pf}{M_\delta(\pf)\nabla v}$, whereas the
individual forms differ for non-constant mobility. For constant mobility, $a_2$
vanishes and Eq.~\eqref{eq:continuous} reduces to the fourth-order problem
treated in the CHE case~\cite{Antonietti:2016,Dedner:2024} and generally in~\cite{Dedner:2022}, albeit, without the logarithmic potential.

\begin{remark}[$\Delta$ versus $\nabla^2$ notation]\label{rem:form} For the
$C^1$-C VES, which conforms to $H^2$, considered here either pair of forms may be used. We work
with the Hessian forms Eqs.~\eqref{eq:a1}--\eqref{eq:a3} , but utilize their
interchange when needed. We mention that the Hessian is also required for the
$C^1$-NC discretizations~\cite{Zhao:2016,Antonietti:2018,Dedner:2022}.
\end{remark}
\section{Virtual Element Spaces}\label{sec:vem} From here on  $\ome$ and the
mesh $\grid$ follows Assumption~\ref{asm:domain}. For the mesh $\grid$, the
elements $\elem\in\grid$ are polygons with edges $\mathcal{F}(\elem)$ and
vertices $\mathcal{V}(\elem)$ in the sense of Assumption~\ref{asm:mesh}. On an
edge $\isec \in \mathcal{F}(\elem)$, $\partial_s\varphi :=
\nabla\varphi\cdot\mb{\tau}$ the tangential derivative, and $\node^\pm \in
\mathcal{V}(\elem)$ the endpoints of $\isec$, ordered such that $\mb{\tau}$
points from $\node_-$ to $\node_+$~\cite{Dedner:2022}.
\subsection{Polynomial approximation}
 Let $\Po^\ell(\omega)$ denote the polynomials of degree at
most $\ell$ on $\omega\in\{\elem, e\}$, with $\Po^\ell(\omega):=\{0\}$
for $\ell \leq -1$ following~\cite{Antonietti:2020,Dedner:2022}. For $\omega \in \{\elem, \isec\}$ and $k \geq 0$ we denote by $\pi_\omega^k:
L^2(\omega) \to \Po^k(\omega)$ the $L^2(\omega)$-orthogonal projection, applied
componentwise to vector- and matrix-valued functions.
\begin{lemma}[Bramble--Hilbert]\label{lem:Bramble}
Under
Assumption~\ref{asm:mesh} it satisfies for $\varphi \in H^q(\elem)$~\cite{Dedner:2024, Brenner:2002}:
\begin{equation}\label{eq:L2approx}
  |(1 - \pi_\elem^k) \varphi|_{H^j(\elem)} \leq C h_\elem^{q-j} |\varphi|_{H^q(\elem)}, \quad 0 \leq j \leq \min\{2, q\}, \quad q \in \{1, 2\},
\end{equation}
with $C > 0$ depending only on $k$ and $\gamma$.
\end{lemma}
\subsection{Degrees of freedom for $C^1$-conformality}\label{sec:VEM} The local
space is constructed as a subspace of the element-wise space similar
to~\cite{Antonietti:2016} with an enlargement to treat the biharmonic
operator~$\Delta^2$, following the notation of~\cite[Eq. 18]{Antonietti:2020} in
the $p = 2$ case and using $\ell \geq 2p -1$:
\begin{align}\label{eq:enlargedSpace}
  \tilde{\funcSpace}_\elem^\ell = \{\varphi \in H^2(\elem):\ &\Delta^2\varphi \in \Po^{\ell}(\elem),\ \varphi|_{\partial \elem} \in C^0(\partial \elem),\ \nabla \varphi|_{\partial \elem} \in [C^0(\partial \elem )]^2, \notag  \\
  &\varphi|_\isec \in \Po^{\max\{3,\ell\}}(\isec),\ \partial_{\mb{n}} \varphi|_\isec \in \Po^{\ell - 1}(\isec)\ \forall \isec \in \mathcal{F}(\elem) \},
\end{align}
where the order $\max\{3,\ell\}$ is to also make it applicable with
Remark.~\ref{rem:ell2} following~\cite{BrezziMarini:2013,Antonietti:2016}.
\begin{definition}[Computable]
Following~\cite[Definition 1]{cangiani:2017}, a term is said to be computable if it can be evaluated using only the degrees of freedom (dofs) of the VES.
\end{definition}
For a virtual function $\varphi \in \tilde{\funcSpace}^\ell_\elem$ the projection
$\pi_\elem^k$ is in general not computable just from its dofs.
Following~\cite{Dedner:2022,Dedner:2024} we therefore introduce computable
value, gradient, and Hessian projections in Sec.~\ref{sec:projections}, and
construct the local space $V_\elem^\ell \subset \tilde{\funcSpace}^\ell_\elem$ such that
they coincide with $\pi_\elem^\ell$, $\pi_\elem^{\ell-1}\nabla$, and
$\pi_\elem^{\ell-2}\nabla^2$, respectively. To do this, we introduce a notion of
understanding the dof of the problem and constraints.
\begin{definition}[Degree of Freedom Tuple]
Following~\cite[Definition 4.1]{Dedner:2022} a dof Tuple  $\mathcal{M} \in \mathbb{Z}^5$ corresponds to the dofs per indicator:
\begin{equation}
  \mathcal{M} = (d_0^\node, d_1^\node, d_0^\isec, d_1^\isec, d_0^\elem),
\end{equation}
where $d_j^\node$ and $d_j^\isec$ denote the polynomial order of the dofs
associated with the vertices and intersections, respectively, with $j = 0$
corresponding to the value and $j = 1$ to the first derivative, and
$d_0^\elem$ denotes the order of the dofs associated with the interior of the
element $\elem$. If $d_j^{\vartheta} < 0$ for $\vartheta \in \{\nu, \isec, \elem\}$ then this indicates no dofs.
\end{definition}
\begin{definition}[Local dofs]\label{def:localDofs}
Following the dof tuple $\mathcal{M}$, the element-wise dofs for some $\varphi$ are associated as~\cite[Definition 4.2]{Dedner:2022}:
\begin{enumerate}[label=(C\arabic*)]
  \item $h_\node^j \nabla^j \varphi(\node)$ for $j \in \{0,1\}$ and for each vertex
  $\node\in\mathcal{V}(\elem)$, where $h_\node$ is the average of $h_\elem$ for
  elements $\elem \in \grid$ containing the node $\node$;
  \item the moments $h_\isec^{-1+j}\int_\isec \partial^j_{\mb{n}} \varphi\, \chi\, ds$ for
  $\chi\in\Po^{d_j^\isec}(\isec)$, $j \in \{0,1\}$, and each $\isec \in
  \mathcal{F}(\elem)$, with $h_\isec := |\isec|$;
  \item the moments $h_\elem^{-2} \int_{\elem} \varphi\, \chi\, d\ics$ for $\chi\in\Po^{d_0^\elem}(\elem)$.
\end{enumerate}
\end{definition}
The dof tuple of the $C^1$-C VES for the biharmonic
problem~\cite{BrezziMarini:2013,Antonietti:2016,Antonietti:2020} is, for the $C^1$-C enlarged space $\tilde{\funcSpace}_\elem^\ell$:
\begin{equation}\label{eq:dofTupEnlarge}
  \tilde{\mathcal{M}}_{C^1\mathrm{-C}} = \{0,0, \ell -4, \ell -3, \ell\},
\end{equation}
and for $\funcSpace_\elem^\ell$ with $\ell
\geq 3$~\cite{Dedner:2022, Dedner:2024b}:
\begin{equation}\label{eq:dofTup}
  \mathcal{M}_{C^1\mathrm{-C}} = (0,0,\ell - 4, \ell - 3, \ell -4),
\end{equation}
i.e., the dof set $\Lambda^\elem_{C^1\mathrm{-C}} := \{\lambda_1^\elem,
\lambda_2^\elem, \ldots\}$ satisfying $\lambda_j(\phi_i) = \delta_{ij}$ for
monomial basis functions $\{\phi_1, \phi_2, \ldots\}$ over $\elem$ consists
of~\cite{Dedner:2024b}:
\begin{enumerate}[label=(D\arabic*)]
  \item\label{dof:vertex} the values $\varphi(\node)$ and scaled gradients $h_\node \nabla \varphi(\node)$ at each vertex $\node \in \mathcal{V}(\elem)$;
  \item\label{dof:edgeValue} the moments $h_\isec^{-1}\int_\isec \varphi\, \chi\, ds$ for $\chi \in \Po^{\ell-4}(\isec)$ and $\isec \in \mathcal{F}(\elem)$;
  \item\label{dof:edgeNormal} the moments $\int_\isec \partial_{\mb{n}}\varphi\, \chi\, ds$ for $\chi \in \Po^{\ell-3}(\isec)$ and $\isec \in \mathcal{F}(\elem)$;
  \item\label{dof:interior} the moments $h_\elem^{-2}\int_\elem \varphi\, \chi\, d\ics$ for $\chi \in \Po^{\ell-4}(\elem)$,
\end{enumerate}
where the polynomials $\chi$ are taken from scaled monomial bases. For $\isec
\in \mathcal{F}(\elem)$ we denote by $\Lambda^{\elem,\isec}_{C^1\mathrm{-C}}
\subset \Lambda^\elem_{C^1\mathrm{-C}}$ the dofs that only depend on the traces of
$\varphi$ and $\nabla\varphi$ on $\bar\isec$, i.e., \ref{dof:vertex} at the two
endpoints $\node^\pm_\isec$ of $\isec$ together with \ref{dof:edgeValue} and~\ref{dof:edgeNormal} on $\isec$.
\subsection{Projections}\label{sec:projections}
Following~\cite[Section 4.2]{Dedner:2022} and~\cite[Section 3.1]{Dedner:2024},
we first introduce an element value projection $\Pi_0^\elem: \tilde{\funcSpace}_\elem^\ell
\to \Po^\ell(\elem)$, an edge value projection $\Pi_0^\isec: \tilde{\funcSpace}_\elem^\ell
\to \Po^\ell(\isec)$, and an edge normal projection $\Pi_1^\isec:
\tilde{\funcSpace}_\elem^\ell \to \Po^{\ell-1}(\isec)$, which must be computable from
the dofs $\Lambda^\elem_{C^1\mathrm{-C}}$, and then define the gradient and Hessian
projections from these by integration by parts. On the vertices $\node \in
\mathcal{V}(\elem)$ we use the vertex value and gradient projections
\begin{equation}\label{eq:vertexProj}
  \Pi_0^\node \varphi := \varphi(\node), \qquad \Pi_1^\node \varphi := \nabla\varphi(\node), \qquad \forall\varphi \in \tilde{\funcSpace}_\elem^\ell,
\end{equation}
which are exact and computable, since they coincide with the vertex dofs
\ref{dof:vertex} up to the scaling $h_\node$.
\begin{definition}[Dof compatible projections]\label{def:proje} Let $I: U \to U$
be an identity operator for an appropriate choice of $U$.
Following~\cite[Definition 4.9]{Dedner:2022} and~\cite[Assumption
3.2]{Dedner:2024}, we say that $\Pi_0^\elem$, $\Pi_0^\isec$, and $\Pi_1^\isec$
are dof compatible if for $\varphi \in \tilde{\funcSpace}_\elem^\ell$ they are
linear combinations of the dofs $\Lambda^\elem_{C^1\mathrm{-C}}(\varphi)$ with the
following properties:
\begin{enumerate}[label=(P\arabic*)]
  \item The value projection $\Pi_0^\elem\varphi \in \Po^\ell(\elem)$ satisfies
  \begin{equation}\label{eq:elemValue}
    \innerProdSmall{(I - \Pi_0^\elem )\varphi}{\chi}_\elem = 0, \quad \forall \chi \in \Po^{\ell-4}(\elem),
  \end{equation}
  and $\Pi_0^\elem q = q$ for all $q \in \Po^\ell(\elem)$.
  \item For each edge $\isec \in \mathcal{F}(\elem)$, the edge projection $\Pi_0^\isec \varphi \in \Po^\ell(\isec)$ satisfies
  \begin{equation}\label{eq:edgeValue}
  \begin{gathered}
    \Pi_0^\isec\varphi(\node^\pm) = \Pi_0^{\node^\pm}\varphi, \qquad \partial_s(\Pi_0^\isec\varphi)(\node^\pm) = \Pi_1^{\node^\pm}\varphi\cdot\mb{\tau}, \\
    \innerProdSmall{(I - \Pi_0^\isec )\varphi}{\chi}_\isec = 0, \quad \forall \chi \in \Po^{\ell-4}(\isec),
  \end{gathered}
  \end{equation}
  and $\Pi_0^\isec q = q|_\isec$ for all $q \in \Po^\ell(\elem)$.
  \item For each edge $\isec \in \mathcal{F}(\elem)$, the edge normal projection $\Pi_1^\isec \varphi \in \Po^{\ell-1}(\isec)$ satisfies
  \begin{equation}\label{eq:edgeNormal}
  \begin{gathered}
    \Pi_1^\isec\varphi(\node^\pm) = \Pi_1^{\node^\pm}\varphi\cdot\mb{n}, \\
    \innerProdSmall{(\partial_{\mb{n}} - \Pi_1^\isec )\varphi}{\chi}_\isec = 0, \quad \forall \chi \in \Po^{\ell-3}(\isec),
  \end{gathered}
  \end{equation}
  and $\Pi_1^\isec q = \partial_{\mb{n}} q|_\isec$ for all $q \in \Po^\ell(\elem)$.
\end{enumerate}
\end{definition}
The edge conditions differ from those for the NC dof tuple in~\cite[Assumption
3.2]{Dedner:2024}, since the vertex gradients \ref{dof:vertex} are now dofs, to
adhere to the $C^1$-C in~\cite{Antonietti:2016}, and the edge moments
are of degree $\ell-4$ and $\ell-3$, following Eq.~\eqref{eq:dofTup}. Since $\varphi|_\isec
\in \Po^\ell(\isec)$ and $\partial_{\mb{n}}\varphi|_\isec \in
\Po^{\ell-1}(\isec)$ for $\varphi \in \tilde{\funcSpace}_\elem^\ell$, the edge
projections therefore reproduce the traces exactly:
\begin{equation}\label{eq:edgeExact}
  \Pi_0^\isec \varphi = \varphi|_\isec, \qquad \Pi_1^\isec \varphi = \partial_{\mb{n}}\varphi|_\isec \qquad \forall \varphi \in \tilde{\funcSpace}_\elem^\ell.
\end{equation}
In contrast, the element value projection is not uniquely determined by
Definition~\ref{def:proje}, since Eq.~\eqref{eq:elemValue} only fixes the
moments up to degree $\ell-4$. There are multiple dof compatible choices; one
example, based on a constrained least squares (CLS) problem, is given in~\cite[Example
4.11]{Dedner:2022}, see also~\cite{Dedner:2024b}, which will be how we define these projections uniquely. Regardless, the results below hold for any
dof compatible choice.
\begin{definition}[Gradient and Hessian projections]\label{def:projGrad}
Following~\cite[Definition 4.10]{Dedner:2022} and~\cite[Definitions 3.3 and
3.4]{Dedner:2024}, for $\varphi \in \tilde{\funcSpace}_\elem^\ell$ the gradient
projection $\Pi_1^\elem \varphi \in [\Po^{\ell-1}(\elem)]^2$ and the Hessian
projection $\Pi_2^\elem\varphi \in [\Po^{\ell-2}(\elem)]^{2\times 2}$ are defined by
\begin{align}
  \int_\elem \Pi_1^\elem \varphi \cdot \mb{\chi} \, d\ics &= -\int_\elem \Pi_0^\elem \varphi \, \nabla \cdot \mb{\chi} \, d\ics + \sum_{\isec \in \mathcal{F}(\elem)} \int_\isec \Pi_0^\isec \varphi \, \mb{\chi} \cdot \mb{n} \, ds, \label{eq:projGrad}\\
  \int_\elem \Pi_2^\elem \varphi : \mb{\zeta} \, d\ics &= -\int_\elem \Pi_1^\elem \varphi \cdot (\nabla \cdot \mb{\zeta}) \, d\ics \nonumber\\
  &\quad + \sum_{\isec \in \mathcal{F}(\elem)} \int_\isec \Big( \Pi_1^\isec \varphi \, (\mb{n} \otimes \mb{n}) + \partial_s \big(\Pi_0^\isec \varphi\big) (\mb{\tau} \otimes \mb{n}) \Big) : \mb{\zeta} \, ds, \label{eq:projHess}
\end{align}
for all $\mb{\chi} \in [\Po^{\ell-1}(\elem)]^2$ and $\mb{\zeta} \in [\Po^{\ell-2}(\elem)]^{2\times 2}$,
where $(\nabla\cdot\mb{\zeta})_i := \sum_{j} \partial_j \zeta_{ij}$ denotes the row-wise
divergence.
\end{definition}
The edge term in Eq.~\eqref{eq:projHess} follows from integrating
$\int_\elem \nabla^2\varphi : \mb{\zeta} \, d\ics$ by parts and splitting $\nabla \varphi
= \partial_{\mb{n}}\varphi\, \mb{n} + \partial_s\varphi\, \mb{\tau}$ on each
edge, which gives $\nabla\varphi \cdot (\mb{\zeta}\mb{n}) = \partial_{\mb{n}}\varphi
(\mb{n}\otimes\mb{n}):\mb{\zeta} + \partial_s\varphi(\mb{\tau}\otimes\mb{n}):\mb{\zeta}$.
By dof compatibility, all three element projections are computable and exact on
polynomials, i.e., $\Pi_{\redpol}^\elem p = \nabla^{\redpol} p$ for $p \in \Po^\ell(\elem)$
and $\redpol \in \{0,1,2\}$ following Def.~\ref{def:proje}.

\subsection{The local and global virtual element spaces}
As in~\cite[Definition 4.12]{Dedner:2022} and~\cite[Definition
3.6]{Dedner:2024}, see also~\cite{Ahmad:2013,Antonietti:2016}, the moments of
degree $\ell-3$ to $\ell$ that are added by enlarging $\Delta^2\varphi \in
\Po^\ell(\elem)$ in Eq.~\eqref{eq:enlargedSpace} are fixed by the value projection:
\begin{equation}\label{eq:localSpace}
  \funcSpace_\elem^\ell := \Big\{\varphi \in \tilde{\funcSpace}_\elem^\ell : \innerProdSmall{(I- \Pi_0^\elem) \varphi}{\chi}_\elem = 0 \quad \forall \chi \in \Po^\ell(\elem)\Big\}.
\end{equation}
By Eq.~\eqref{eq:elemValue} the moments against $\Po^{\ell-4}(\elem)$ already
vanish, so only the moments of degree $\ell-3$ to $\ell$ are new constraints.
In contrast to the NC case~\cite[Eq.~(4.8)]{Dedner:2022}, no edge
conditions are required, since the edge projections are exact on
$\tilde{\funcSpace}_\elem^\ell$ by Eq.~\eqref{eq:edgeExact}. The space in
Eq.~\eqref{eq:localSpace} imposes at most $\dim\Po^\ell(\elem) -
\dim\Po^{\ell-4}(\elem)$ conditions on $\tilde{\funcSpace}_\elem^\ell$.  The global extension of $V_\elem^\ell$ is:
\begin{equation}\label{eq:globalSpace}
  \funcSpace_h^\ell := \{\varphi|_\elem \in \funcSpace_\elem^\ell \ \forall \elem \in \grid\},
\end{equation}
where the dofs \ref{dof:vertex}--\ref{dof:edgeNormal} are shared between
neighboring elements, where, as usual, the edge moments on an interior
intersection $\isec = \partial\elem^+ \cap \partial\elem^-$ are defined with
respect to a fixed normal and orientation of $\isec$~\cite{BeiraoDaVeiga:2013}. The traces $\varphi|_\isec$ and
$\partial_{\mb{n}}\varphi|_\isec$ are determined by
$\Lambda^{\elem,\isec}_{C^1\mathrm{-C}}$ due to Eq.~\eqref{eq:edgeExact}, so the traces of $\varphi$ and $\nabla\varphi$
match across interior edges $e \in \mathcal{F}_h^i$ and $\funcSpace_h^\ell \subset H^2(\ome)$. The
Neumann condition is imposed by setting $\Pi_1^{\node^\pm}\varphi\cdot\mb{n} = 0$
at the endpoints of each boundary edge $\isec \in \mathcal{F}_h^\partial$ and the
moments \ref{dof:edgeNormal} on $\isec$ to zero, which gives
$\partial_{\mb{n}}\varphi|_\isec = \Pi^\isec_1\varphi = 0$.
\begin{definition}[unisolvent]
A dof set $\Lambda^\elem$ is said to be unisolvent for a space $\funcSpace_\elem^\ell$ if the
mapping $\Lambda^\elem: \funcSpace_\elem^\ell \to \R^{|\Lambda^\elem|}$ is bijective, i.e., if $\Lambda^\elem(\varphi) = 0$ implies $\varphi = 0$ for $\varphi \in \funcSpace_\elem^\ell$.
\end{definition}
\begin{lemma}[Unisolvence and $L^2$-properties]\label{lem:projections}
Let $\ell \geq 3$, $\elem \in \grid$, and let $\Pi_0^\elem$, $\Pi_0^\isec$, and
$\Pi_1^\isec$ be dof compatible in the sense of Definition~\ref{def:proje}. Then
the following holds.
\begin{enumerate}[label=(\roman*)]
  \item $\Po^\ell(\elem) \subset \funcSpace_\elem^\ell$, and the dof set
  $\Lambda^\elem_{C^1\mathrm{-C}}$ is unisolvent for $\funcSpace_\elem^\ell$; in particular,
  $\dim\funcSpace_\elem^\ell = |\Lambda^\elem_{C^1\mathrm{-C}}|$.
  \item For all $\varphi \in \funcSpace_\elem^\ell$ and $\isec \in \mathcal{F}(\elem)$,
  \begin{align}\label{eq:projL2}
    \Pi_0^\isec \varphi &= \varphi|_\isec, \qquad \Pi_1^\isec \varphi = \partial_{\mb{n}}\varphi|_\isec, \\
    \Pi_0^\elem \varphi &= \pi_\elem^\ell \varphi, \qquad \Pi_1^\elem\varphi = \pi_\elem^{\ell-1}\nabla\varphi, \qquad \Pi_2^\elem\varphi = \pi_\elem^{\ell-2}\nabla^2\varphi. \nonumber
  \end{align}
\end{enumerate}
\end{lemma}
\begin{proof}
The procedure follows similarly to that of \cite[Lemmas 4.13 and
4.14]{Dedner:2022} using a counting argument, see also~\cite{Antonietti:2020} and~\cite[Lemma 4.7]{Dedner:2022}.
\end{proof}
\begin{remark}[$\ell = 2$ case]\label{rem:ell2} Following
the~\cite{Antonietti:2016} case also highlighted in~\cite{Dedner:2024b}, the
case $\ell = 2$ is special, as it violates the constraint $\ell \geq 3$
prescribed in~\cite{Antonietti:2020}, but can be obtained by also imposing the
CLS for $\varphi \in V_E^2$ due to
\begin{equation}
  \int_\elem \Delta \Pi_0^\elem \varphi \, d\ics = \sum_{\isec \in \mathcal{F}(\elem)} \int_\isec \Pi_1^\isec \varphi \, ds.
\end{equation}
\end{remark}
\begin{remark}[Projections and derivatives]\label{rem:projDerivatives} In
general $\nabla\Pi_0^\elem\varphi \neq \Pi_1^\elem\varphi$ and
$\nabla^2\Pi_0^\elem\varphi \neq \Pi_2^\elem\varphi$ for $\varphi \in
\funcSpace_\elem^\ell$, as equality holds for $\varphi \in \Po^\ell(\elem)$. By
Lemma~\ref{lem:projections}, $\int_\elem \Pi_0^\elem \varphi \, d\ics =
\int_\elem \varphi \, d\ics$ for $\varphi \in \funcSpace_\elem^\ell$, and the
estimate in Lemma.~\ref{lem:Bramble} applies to $\nabla^{\redpol}\varphi -
\Pi_{\redpol}^\elem\varphi$ with $k = \ell - \redpol$ for $\redpol \in
\{0,1,2\}$.
\end{remark}
\subsection{Non-conforming spaces}
Of interest in the VEM litterature is also NC spaces and some of their characteristics. As such we highlight them below, before we proceed with stability analysis of the $C^1$-C case.
\begin{remark}[Non-conformality to $C^0$]\label{rem:C0NC} $C^0$-NC  VES of Morley
type~\cite{Morley:1968,Zhao:2016,Antonietti:2018,Zhao:2018,Dedner:2022,Dedner:2024}
require fewer dofs per element $\elem$, but they are not subspaces of
$H^2(\ome)$, and the Morley-type spaces are not even subspaces of $H^1(\ome)$.
Their analysis would require broken versions of the forms
Eqs.~\eqref{eq:a1}--\eqref{eq:a3}, a broken Sobolev embedding for the term
$a_2$, and control of the consistency error due to jumps over edges $e$. We
restrict ourselves to the conforming space $\funcSpace_h^\ell$ and only consider
this space in Sec.~\ref{sec:numerics}, and we refer to~\cite{Dedner:2024} for
the NC case for the CHE. For other NC constructions and their relation to
conformity, we refer to~\cite{Dedner:2022, Dedner:2024b} which also contains the dof tuple:
\begin{equation}
\mathcal{M}_{C^0C-NC} = (0, -1, \ell -3, \ell -2, \ell - 4).
\end{equation}
\end{remark}
\begin{remark}[Conformality to $C^0$, non-conformality to
$C^1$]\label{rem:C0C1nc} Another class of $C^1$-NC spaces conform at least to
$C^0$, see~\cite{Zhao:2016, Zhang:2020b}. As examplified
in~\cite{Dedner:2022} the prescribed dof tuple of~\cite{Zhao:2016, Zhang:2020b} is:
\begin{equation}
\mathcal{M}_{C^0C^1-NC} = (0, -1, \ell -2, \ell -2, \ell - 4).
\end{equation}
\end{remark}
Furthermore, we note that the enlarged VES $\tilde{\funcSpace}_\elem^\ell$ and
its dof tuple in Eq.~\eqref{eq:dofTupEnlarge} also is modified in accordance to
the NC condition. We refer to~\cite{Dedner:2022,Dedner:2024} for these cases.
\section{Virtual Element Discretization}\label{sec:disc}
So far, the space $\funcSpace_\elem^\ell$ and the projections
$\Pi^\omega_\alpha$ have been constructed element-wise. We extend this by
formulating global discrete forms from element contributions in the same way,
i.e., for $z, \pf, v \in \funcSpace_h^\ell$,
\begin{equation}\label{eq:componentwise}
  a_{j,h}(z; \pf,v) = \sum_{\elem \in \grid} a_{j,\elem}(z|_\elem; \pf|_\elem,v|_\elem),
\end{equation}
where the first argument $z$ enters only through the non-linear
$M_\delta$-dependent terms. We utilize the value, gradient, and Hessian
projections of Sec.~\ref{sec:projections} for the VEM context, since the
integrands of $a_1$, $a_2$ and $a_3$ are not computable for virtual functions,
we replace them by projections, and add stabilization $S^{(j)}_\elem:
\funcSpace_\elem^\ell \times \funcSpace_\elem^\ell \to \R$, $j \in \{1, 0,
-1\}$, given by the scaled dofi-dofi
stabilizer~\cite{Dedner:2024,BeiraoDaVeiga:2013, Chen:2022}:
\begin{equation}\label{eq:dofidofi}
  S_\elem^{(j)}(z;\pf,v) = \beta_\elem^{(j)}(z) h_\elem^{2j}\sum_{\lambda_i \in \Lambda^\elem_{C^1\mathrm{-C}}} \lambda_i(\pf) \lambda_i(v),
\end{equation}
with dofs $\lambda_i$ and element-wise stabilization parameters
$\beta_\elem^{(j)}(z) > 0$, see~\cite{Dedner:2024}. The power $h_\elem^{2j}$
matches the $L^2$-, $H^1$-, and $H^2$-scaling for $j = 1, 0, -1$, respectively,
which we come back to in Assumption~\ref{asm:stab}. All coefficients
$\beta_\elem^{(j)}$ are evaluated at the value projection of a function $z \in
\funcSpace_h^\ell$, and for $z, \pf, v \in \funcSpace_h^\ell$ a possible choice
is~\cite{Dedner:2024}:
\begin{align}
  m_h(\pf,v) &:= \sum_{\elem\in\grid} \Big( \innerProdSmall{\Pi_0^\elem \pf}{\Pi_0^\elem v}_\elem + S^{(1)}_\elem\big((I - \Pi_0^\elem)\pf,(I - \Pi_0^\elem)v\big) \Big), \label{eq:mh}\\
  a_{1,h}(z; \pf,v) &:= \sum_{\elem\in\grid} \Big( \innerProdSmall{\rho_1(\Pi_0^\elem z)\, \Pi_1^\elem \pf}{\Pi_1^\elem v}_\elem \nonumber\\
  &\qquad\qquad + S^{(0)}_\elem\big((I - \Pi_0^\elem)\pf,(I - \Pi_0^\elem)v\big) \Big), \label{eq:a1h}\\
  a_{2,h}(z; \pf,v) &:= \sum_{\elem\in\grid} \innerProdSmall{\rho_2(\Pi_0^\elem z)\, (\Pi_2^\elem \pf)\, \Pi_1^\elem \pf}{\Pi_1^\elem v}_\elem, \label{eq:a2h}\\
  a_{3,h}(z; \pf,v) &:= \sum_{\elem\in\grid} \Big( \innerProdSmall{\rho_3(\Pi_0^\elem z)\, \Pi_2^\elem \pf}{\Pi_2^\elem v}_\elem \nonumber\\
  &\qquad\qquad + S^{(-1)}_\elem\big((I - \Pi_0^\elem)\pf,(I - \Pi_0^\elem)v\big) \Big). \label{eq:a3h}
\end{align}
Since $\rho_1$ changes sign at $\Pi_0^\elem z = \pm \sqrt{1 - \theta/\theta_c}$, the stabilization
$S_\elem^{(0)}$ of $a_{1,h}$ is not weighted by $\rho_1$ itself but by the
non-negative coefficient part
\begin{equation}\label{eq:betazero}
  \beta^{(0)}_\elem(z)  :=  M_\delta(\Pi_0^\elem z)(W''_{\delta_W}(\Pi_0^\elem z) + \theta_c),
\end{equation}
and $  \beta^{(-1)}_\elem(z) = \rho_3(\Pi_0^\elem z), \beta^{(1)}_\elem = 1$. In
this scheme, the forms are used with $z = \pf$, and we abbreviate
\begin{equation}
  a_{j,h}(\pf;v) := a_{j,h}(\pf;\pf,v), \qquad j \in \{1,2,3\}.
\end{equation}
\subsection{Boundedness of the forms}\label{sec:bounded}
We now show that the discrete forms in Eqs.~\eqref{eq:mh}--\eqref{eq:a3h} are
bounded uniformly in $h$, that $m_h$ and $a_{3,h}$ are stable, and that the forms
depend Lipschitz continuously on the coefficient argument $z$. Throughout, $C$
denotes a generic constant independent of $h$ and $\elem$, which may depend on
$\ell$ and on the mesh regularity parameter $\gamma$ of Assumption~\ref{asm:mesh}.
Since $\funcSpace_h^\ell \subset H^2(\grid)$, we have $|v|_{H^j(\grid)}^2 =
\sum_{\elem\in\grid} |v|_{H^j(\elem)}^2$ for $v \in \funcSpace_h^\ell$ and $j \in
\{0,1,2\}$.
\begin{Assumption}[Uniform bounds]\label{asm:linfty} Let $\pf \in H^2(\grid)$ and $\grid$ satisfies Assumptions~\ref{asm:domain} and \ref{asm:mesh}. Then there exists a constant $C_\infty \in \R_{>0}$:
\begin{equation}\label{eq:linfty}
  \norm{\pf}_{L^\infty(\grid)} \leq C \norm{\pf}_{H^2(\grid)} \leq C_\infty,
\end{equation}
following the Morrey identity in Eq.~\eqref{eq:morrey}. Moreover, we assume that
$\delta$ from Sec.~\ref{sec:regularization} is picked sufficiently small such
that $C_\infty + 1 \ll \delta^{-1}$.
\end{Assumption}
Assumptions such as~\ref{asm:linfty} are standard in the analysis of discretizations of the
CHE~\cite{ElliottFrench:1989,Antonietti:2016,Dedner:2024}.
Since $\delta, \delta_W > 0$, the weights $\rho_i$ are defined and bounded on
bounded subsets of $\R$ (Lemma~\ref{lem:weights}), so the constant $C_\infty$ in Eq.~\eqref{eq:linfty} is not
needed to be known for the discrete forms to be well defined, but only to make the constants
$\rho_{\max}(R)$ and $L_i(R)$ in the following lemmas uniform along the discrete
solutions.
\begin{Assumption}[Stabilization]\label{asm:stab}
There exist constants $0 < c_* \leq c^*$ such that for $j \in \{1, 0, -1\}$, $q :=
1 - j$, and all $\elem \in \grid$
\begin{equation}\label{eq:stab}
  c_* |w|_{H^q(\elem)}^2 \leq h_\elem^{2j}\sum_{\lambda_i \in \Lambda^\elem_{C^1\mathrm{-C}}} \lambda_i(w)^2 \leq c^* |w|_{H^q(\elem)}^2, \qquad \forall w \in \{\varphi \in \funcSpace_\elem^\ell: \Pi_0^\elem \varphi = 0\},
\end{equation}
and there exist constants $0 < \beta_* \leq \beta^*$ with $\beta_* \leq
\beta_\elem^{(j)} \leq \beta^*$, where $c_*, c^*, \beta_*, \beta^*$ are independent of $h$
and $\elem$. In particular,
\begin{equation}
\beta_* c_* |w|_{H^q(\elem)}^2 \leq S^{(j)}_\elem(w,w)
\leq \beta^* c^* |w|_{H^q(\elem)}^2,
\end{equation}

for $w \in H^q(\elem)$.
\end{Assumption}
With Assumption~\ref{asm:stab} we can understand the stabilization in the CLS
sense similarly to~\cite{Dedner:2024b}.
The semi-norm $|\cdot|_{H^q(\elem)}$ is
a norm on the kernel sub-space of $\funcSpace_\elem^\ell$ under $\Pi_0^\elem$:
\begin{equation}
\funcSpace_\elem^{\ell,\star} = \{w \in \funcSpace_\elem^\ell :
\Pi_0^\elem w = 0\},
\end{equation}
since $|w|_{H^q(\elem)} = 0$ implies $w \in
\Po^{q-1}(\elem) \subset \Po^\ell(\elem)$ for $q \geq 1$ and thus $w =
\Pi_0^\elem w = 0$. We can also see that powers of $h_\elem$ introduced in
Eq.~\eqref{eq:dofidofi} follow from a scaling argument: with the scaling of the
dofs in Def.~\ref{def:localDofs}, every dof of a function of order one varying
on the length scale $h_\elem$ is $\mathcal{O}(1)$, while $\norm{w}_{L^2(\elem)}^2
\simeq h_\elem^2$, $|w|_{H^1(\elem)}^2 \simeq 1$, and $|w|_{H^2(\elem)}^2 \simeq
h_\elem^{-2}$. Assumption~\ref{asm:stab} is a standard stability assumption
for the dofi-dofi stabilization of $C^1$-C virtual
elements~\cite{Dedner:2024b}, and a rigorous proof in the
second-order case can be found in~\cite{BeiraoDaVeiga:2017,ChenHuang:2018}.
\begin{lemma}[Stability of the projections]\label{lem:projStab}
Let $\elem \in \grid$, $\redpol \in \{0,1,2\}$, and $v \in \funcSpace_\elem^\ell$. Then
\begin{align}
  \norm{\Pi_{\redpol}^\elem v}_{L^2(\elem)} &\leq |v|_{H^{\redpol}(\elem)}, \label{eq:projStabL2}\\
  |(I - \Pi_0^\elem) v|_{H^j(\elem)} &\leq C_I\, |v|_{H^j(\elem)}, \qquad j \in \{0,1,2\}, \label{eq:projStabHs}\\
  \norm{\Pi_{\redpol}^\elem v}_{L^p(\elem)} &\leq C_P \norm{\nabla^{\redpol} v}_{L^p(\elem)}, \qquad p \in [2,\infty], \label{eq:projStabLp}
\end{align}
with constants $C_I, C_P \geq 1$ depending only on $\ell$ and $\gamma$.
\end{lemma}
\begin{proof}
By Lemma~\ref{lem:projections}, $\Pi_{\redpol}^\elem v =
\pi_\elem^{\ell-\redpol}\nabla^{\redpol} v$ for $v \in \funcSpace_\elem^\ell$,
so Eq.~\eqref{eq:projStabHs} and Eq.~\eqref{eq:projStabL2} follows since the
orthogonal $L^2(\elem)$-projection $\pi_\elem^{\ell - \redpol}$ has norm one. For $j = 0$, Eq.~\eqref{eq:projStabHs}
holds with $C_I = 1$ for the same reason, and for $j \in \{1,2\}$ it is
Lemma.~\ref{lem:Bramble} with $q = j$. For
Eq.~\eqref{eq:projStabLp}, let $k \geq 0$ and $\chi \in \Po^k(\elem)$. Since
$\elem$ is star-shaped following Assumption~\ref{asm:mesh} the equivalence of
norms on polynomials on a reference ball and a scaling
argument~\cite{Brenner:2002} yield the inverse estimate
$\norm{\chi}_{L^\infty(\elem)} \leq C |\elem|^{-1/2}\norm{\chi}_{L^2(\elem)}$.
For $g \in L^p(\elem)$ we thus obtain with Hölder's inequality
\begin{equation*}
  \norm{\pi_\elem^k g}_{L^p(\elem)} \leq |\elem|^{1/p}\norm{\pi_\elem^k g}_{L^\infty(\elem)}
  \leq C |\elem|^{1/p-1/2}\norm{g}_{L^2(\elem)} \leq C \norm{g}_{L^p(\elem)},
\end{equation*}
and Eq.~\eqref{eq:projStabLp} follows with $g = \nabla^{\redpol} v$ and $k = \ell - \redpol$.
\end{proof}
In particular, Eq.~\eqref{eq:projStabLp} with $\redpol = 0$ and $p = \infty$ and
Assumption~\ref{asm:linfty} give the a priori bound
\begin{equation}\label{eq:Rinfty}
  \norm{\Pi_0^\elem \pf_h}_{L^\infty(\elem)} \leq R_\infty := C_P C_\infty \qquad \forall \elem \in \grid,
\end{equation}
with $R_\infty \in \R_{> 0}$ so that all value projections in
Eqs.~\eqref{eq:a1h}--\eqref{eq:a3h} are evaluated on $[-R_\infty, R_\infty]$
along the discrete solution. Accordingly, for $R > 0$ we define the set of
admissible coefficient arguments
\begin{equation}\label{eq:admissible}
  Z_R := \{z \in \funcSpace_h^\ell : \norm{\Pi_0^\elem z}_{L^\infty(\elem)} \leq R \ \forall \elem \in \grid\},
\end{equation}
so that $\pf_h \in Z_{R_\infty}$, which is the value projection
counterpart to Assumption~\ref{asm:linfty}.
\begin{lemma}[Lipschitz bounds]\label{lem:weights} Let $\delta, \delta_W \in
(0,1)$, $\kappa > 0$, and let $\rho_1, \rho_2, \rho_3$ be given by
Eq.~\eqref{eq:weights}, evaluated with $\Pi_0^\elem$ and $\beta_E^{(0)}$ by
Eq.~\eqref{eq:betazero}. For every $R \in \R_{>0}$ there exist constants
$\rho_{\max}(R)$ and Lipschitz constant $L_i(R)$, $i \in \{1,2,3\}$, such that
for all $\pf_h, \pf_h' \in Z_R$ and $\elem \in \grid$:
\begin{equation}\label{eq:weightBounds}
  |\rho_i(\Pi_0^\elem \pf_h)| \leq \rho_{\max}(R), \quad |\rho_i(\Pi_0^\elem \pf_h) - \rho_i(\Pi_0^\elem \pf_h')| \leq L_i(R)\, |\Pi_0^\elem \pf_h - \Pi_0^\elem \pf_h'|,
\end{equation}
and $\rho_3(\Pi_0^\elem \pf_h) \geq \rho_{3,\min} := \Cn^2 (\delta/2)^\kappa > 0$ for all $\pf_h \in
Z_R$. If, in addition, $\kappa \geq 1$, $0 < \delta \leq \delta_W$, and
$\delta(1+R) \leq 1$, then for all $\pf_h \in Z_R$:
\begin{equation}\label{eq:weightBoundsExplicit}
\begin{aligned}
  |\rho_1(\Pi_0^\elem \pf_h)| &\leq \frac{\theta}{2}(1 + R + \delta) + \theta_c, \qquad \frac{\theta (\delta/2)^\kappa}{2} \leq \beta_E^{(0)}(\pf_h) \leq \frac{\theta}{2}(1 + R + \delta), \\
  |\rho_2(\Pi_0^\elem \pf_h)| &\leq \Cn^2 \kappa (1 + R + \delta), \qquad
  \rho_{3,\min} \leq \rho_3(\Pi_0^\elem \pf_h) \leq \Cn^2,
\end{aligned}
\end{equation}
so that $\rho_{\max}(R) := \max\{ \rho_{1,\max}(R), \rho_{2,\max}(R), \rho_{3,\max}(R) \}$ is bounded.
\end{lemma}
\begin{proof}
By Sec.~\ref{sec:regularization}, $M_\delta \in C^{1,1}_{\mathrm{loc}}(\R)$, so $M_\delta$
and $M_\delta'$ are bounded and Lipschitz continuous on $[-R,R]$, which gives the
claim for $\rho_2 = \Cn^2 M_\delta'$ and $\rho_3 = \Cn^2 M_\delta$. Since $x \mapsto
1/\max(x, \delta_W)$ is bounded by $\delta_W^{-1}$ and Lipschitz continuous with
constant $\delta_W^{-2}$, $W''_{\log,\delta_W}$ is bounded and Lipschitz continuous
on $\R$. As a product of
two bounded Lipschitz continuous functions on $[-R,R]$, $\rho_1 = M_\delta
W''_{\delta_W}$ satisfies Eq.~\eqref{eq:weightBounds}. The lower bound on
$\rho_3$ follows from $M_\delta \geq (\delta/2)^\kappa$, see Sec.~\ref{sec:regularization}.

For Eq.~\eqref{eq:weightBoundsExplicit}, let $B_\elem(\pf_h) := m_\delta(1+\pf_0^\elem \pf_h)\,
m_\delta(1-\pf_0^\elem \pf_h)$, so that $M_\delta = B_\elem^\kappa$. By Eq.~\eqref{eq:mdelta}, $x
\leq m_\delta(x) \leq \max(x, \delta)$ for $x \geq 0$ and $m_\delta(x) =
\delta/2$ for $x < 0$. Hence $B_\elem(\pf_h) = 1 - (\Pi_0^\elem \pf_h)^2 \leq 1$ on $\elem$ for $|\Pi_0^\elem \pf_h| \leq 1 -
\delta$ and $B_\elem(\pf_h) \leq \delta(1 + |\Pi_0^\elem \pf_h|) \leq 1$ otherwise if $R \ll
\delta^{-1}$ which is valid following Eq.~\eqref{eq:Rinfty}. Thus $\rho_3(\Pi_0^\elem \pf_h)
\leq \Cn^2$. For the upper absolute bound of $\rho_2$ we note that:
\begin{equation*}
  m_\delta(1+\Pi_0^\elem \pf_h) + m_\delta(1-\Pi_0^\elem \pf_h) \leq 1 + R + \delta,
\end{equation*}
and
\begin{equation*}
  |B_\elem'(\pf_h)|  \leq m_\delta(1+\Pi_0^\elem\pf_h) + m_\delta(1-\Pi_0^\elem \pf_h),
\end{equation*}
thus for $B^{\kappa -1} \leq 1$  with $\kappa \geq 1$ and since $0 \leq
m_\delta' \leq 1$ we get
\begin{equation}
  \rho_2(\Pi_0^\elem \pf_h) \leq \Cn^2 \kappa(1 + R + \delta).
\end{equation}
Then with $\delta \leq \delta_W$ gives $m_\delta(1\pm \Pi_0^\elem \pf_h)
\leq \max(1 \pm \Pi_0^\elem \pf_h, \delta_W)$, so that
\begin{equation*}
  \frac{B_\elem(\pf_h)^\kappa}{\max(1 \pm \Pi_0^\elem \pf_h, \delta_W)} \leq B_\elem(\pf_h)^{\kappa-1} m_\delta(1 \mp \Pi_0^\elem \pf_h) \leq m_\delta(1 \mp \Pi_0^\elem \pf_h),
\end{equation*}
and thus
\begin{equation}
|\rho_1(\Pi_0^\elem \pf_h)| \leq \frac{\theta}{2}\big(m_\delta(1-\Pi_0^\elem \pf_h) + m_\delta(1+\Pi_0^\elem \pf_h)\big) +
\theta_c B_\elem(\pf_h)^\kappa \leq \frac{\theta}{2}(1+R+\delta) + \theta_c,
\end{equation}
and also
\begin{equation}
  \beta_E^{(0)}(\pf_h) \leq \frac{\theta}{2}(1 + R + \delta).
\end{equation}
In particular,
this bound does not depend on $\delta_W$, since $\delta$ compensates the
regularized singularity of $W''_{\log,\delta_W}$ from Assumption~\ref{asm:delta}.
\end{proof}
The constants $L_i(R)$ in Lemma.~\ref{lem:weights} are only $\delta$-dependent
if $\delta_W \geq \delta$ from Assumption~\ref{asm:delta}, see Sec.~\ref{sec:regularization} for details. We
also note that the Lipschitz constants $L_i(R)$ were not computed, and they will
only be utilized for the theory as existing. Furthermore,  variables $c_\star$
and $c^\star$ can be associated with the non-vanishing upper and lower bounds,
respectively, from Assumption.~\ref{asm:stab}.

\begin{lemma}[Boundedness]\label{lem:bounded}
Let $R > 0$ and $z \in Z_R$. Then for all $\pf, v \in \funcSpace_h^\ell$:
\begin{align}
  |m_h(\pf,v)| &\leq C_m \norm{\pf}_{L^2(\ome)} \norm{v}_{L^2(\ome)}, \label{eq:boundM}\\
  |a_{1,h}(z;\pf,v)| &\leq C_1(R)\, |\pf|_{H^1(\ome)} |v|_{H^1(\ome)}, \label{eq:boundA1}\\
  |a_{2,h}(z;\pf,v)| &\leq C_2(R)\, \norm{\pf}_{H^2(\ome)}^2 \norm{v}_{H^2(\ome)}, \label{eq:boundA2}\\
  |a_{3,h}(z;\pf,v)| &\leq C_3(R)\, |\pf|_{H^2(\ome)} |v|_{H^2(\ome)}, \label{eq:boundA3}
\end{align}
with $C_m := 1 + \beta^* c^*$, $C_1(R) := \rho_{\max}(R)(1 + \beta^* c^* C_I^2)$,
$C_2(R) := \rho_{\max}(R)\, C_P^2 C_S^2$, and $C_3(R) := \rho_{\max}(R)(1 + \beta^*
c^* C_I^2)$, where $C_S \in \R_{>0}$ is given as a constant such that
\begin{equation}
  ||\nabla \pf ||_{L^4(\ome)} \leq C_S ||\pf||_{H^2(\ome)},
\end{equation}
from Eq.~\eqref{eq:sobolev}.
\end{lemma}
\begin{proof}
Since $\Pi_0^\elem q = q$ for $q \in \Po^\ell(\elem)$, we have $\Pi_0^\elem(I -
\Pi_0^\elem) \pf = 0$ for all $\pf \in \funcSpace_\elem^\ell$, so Eq.~\eqref{eq:dofidofi}, the Cauchy--Schwarz inequality,
Assumption~\ref{asm:stab}, and Eq.~\eqref{eq:projStabHs} give for $j \in \{1,0,-1\}$ and $q = 1-j$:
\begin{equation}\label{eq:stabBound}
\begin{aligned}
  \big|S^{(j)}_\elem\big((I - \Pi_0^\elem)\pf,(I - \Pi_0^\elem)v\big)\big|
  &\leq \beta^* c^* |(I - \Pi_0^\elem) \pf|_{H^q(\elem)} |(I - \Pi_0^\elem) v|_{H^q(\elem)} \\
  &\leq \beta^* c^* C_I^2 |\pf|_{H^q(\elem)} |v|_{H^q(\elem)}.
\end{aligned}
\end{equation}
For the polynomial parts, Lemma~\ref{lem:weights} and $\norm{\Pi_0^\elem z}_{L^\infty(\elem)} \leq R$ give
$\norm{\rho_i(\Pi_0^\elem z)}_{L^\infty(\elem)} \leq \rho_{\max}(R)$, and likewise
$\norm{\beta_\elem^{(j)}}_{L^\infty(\elem)} \leq \rho_{\max}(R)$, $j \in \{-1,0\}$. Together with the
Cauchy--Schwarz inequality and Eq.~\eqref{eq:projStabL2} this gives element-wise
\begin{align*}
  |\innerProdSmall{\Pi_0^\elem \pf}{\Pi_0^\elem v}_\elem| &\leq \norm{\pf}_{L^2(\elem)}\norm{v}_{L^2(\elem)}, \\
  |\innerProdSmall{\rho_1(\Pi_0^\elem z)\, \Pi_1^\elem \pf}{\Pi_1^\elem v}_\elem| &\leq \rho_{\max}(R)\, |\pf|_{H^1(\elem)} |v|_{H^1(\elem)}, \\
  |\innerProdSmall{\rho_3(\Pi_0^\elem z)\, \Pi_2^\elem \pf}{\Pi_2^\elem v}_\elem| &\leq \rho_{\max}(R)\, |\pf|_{H^2(\elem)} |v|_{H^2(\elem)},
\end{align*}
and summing over $\elem \in \grid$ with the  Cauchy--Schwarz inequality, i.e.,
Eq.~\eqref{eq:holderDiscrete} with $p_1 = p_2 = 2$, yields
Eqs.~\eqref{eq:boundM}, \eqref{eq:boundA1}, and \eqref{eq:boundA3}. For
$a_{2,h}$, Hölder's inequality~\eqref{eq:holder} with $(p_1,p_2,p_3) = (2,4,4)$
and Eqs.~\eqref{eq:projStabL2} and \eqref{eq:projStabLp} give
\begin{equation*}
  |\innerProdSmall{\rho_2(\Pi_0^\elem z)\, (\Pi_2^\elem \pf)\, \Pi_1^\elem \pf}{\Pi_1^\elem v}_\elem|
  \leq \rho_{\max}(R)\, C_P^2\, |\pf|_{H^2(\elem)} \norm{\nabla \pf}_{L^4(\elem)} \norm{\nabla v}_{L^4(\elem)}.
\end{equation*}
We sum with Eq.~\eqref{eq:holderDiscrete} for the same exponents and use the
embedding in Eq.~\eqref{eq:sobolev}, which applies globally since $\funcSpace_h^\ell
\subset H^2(\ome)$,
which yields Eq.~\eqref{eq:boundA2}.
\end{proof}
\begin{lemma}[Stability]\label{lem:stability}
Let $R > 0$ and $z \in Z_R$. Then for all $v \in \funcSpace_h^\ell$
\begin{align}
  m_h(v,v) &\geq c_m \norm{v}_{L^2(\ome)}^2, \qquad c_m := \min\{1, c_*\}, \label{eq:stabM}\\
  a_{3,h}(z;v,v) &\geq c_3\, |v|_{H^2(\ome)}^2, \qquad c_3 := \rho_{3,\min} \min\{1, c_*\}. \label{eq:stabA3}
\end{align}
\end{lemma}
\begin{proof}
Since $\Pi_0^\elem \equiv \pi_\elem^\ell$ on $\funcSpace_\elem^\ell$ by
Lemma~\ref{lem:projections} the $L^2$-identity
\begin{equation}
\norm{v}_{L^2(\elem)}^2 = \norm{\Pi_0^\elem v}_{L^2(\elem)}^2
+ \norm{(I - \Pi_0^\elem)v}_{L^2(\elem)}^2,
\end{equation}

and Eq.~\eqref{eq:stab} with $j = 1$ and $\beta^{(1)}_\elem = 1$
gives Eq.~\eqref{eq:stabM}. For Eq.~\eqref{eq:stabA3}, let $v^\star := (I - \Pi_0^\elem)v
\in \funcSpace_\elem^{\ell,\star}$. By Lemma~\ref{lem:projections},
$\Pi_2^\elem v = \pi_\elem^{\ell-2}\nabla^2 v$, and since $\nabla^2 \Pi_0^\elem v
\in [\Po^{\ell-2}(\elem)]^{2\times 2}$ we have $(I - \pi_\elem^{\ell-2})\nabla^2 v = (I -
\pi_\elem^{\ell-2})\nabla^2 v^\star$. The $L^2$-orthogonality of $\pi_\elem^{\ell-2}$ thus yields
\begin{equation*}
  |v|_{H^2(\elem)}^2 = \norm{\Pi_2^\elem v}_{L^2(\elem)}^2 + \norm{(I - \pi_\elem^{\ell-2})\nabla^2 v^\star}_{L^2(\elem)}^2
  \leq \norm{\Pi_2^\elem v}_{L^2(\elem)}^2 + |v^\star|_{H^2(\elem)}^2.
\end{equation*}
On the other hand, $\rho_3, \beta^{(-1)} \geq \rho_{3,\min}$, and Eq.~\eqref{eq:stab} with $j = -1$ give
\begin{equation*}
  a_{3,h}(z;v,v) \geq \rho_{3,\min} \sum_{\elem\in\grid} \Big( \norm{\Pi_2^\elem v}_{L^2(\elem)}^2 + c_* |v^\star|_{H^2(\elem)}^2 \Big)
  \geq c_3\, |v|_{H^2(\ome)}^2.
\end{equation*}
\end{proof}
Since $\rho_1$ is not strictly positive $a_{1,h}$ is not coercive, however, we
use Lemma~\ref{lem:stability} to write Lemma~\ref{lem:stabilityA1c} which forms
a G\aa rding-type inequality after time discretization, see
Sec.~\ref{rem:existence}.
\begin{lemma}[Lipschitz continuity in the coefficient]\label{lem:lipschitz}
Let $R > 0$ and $z_1, z_2 \in Z_R$. Then for all $\pf, v \in \funcSpace_h^\ell$
\begin{align}
  |a_{1,h}(z_1;\pf,v) - a_{1,h}(z_2;\pf,v)| &\leq L(R)\, \norm{z_1 - z_2}_{L^\infty(\ome)} |\pf|_{H^1(\ome)} |v|_{H^1(\ome)}, \label{eq:lipA1}\\
  |a_{2,h}(z_1;\pf,v) - a_{2,h}(z_2;\pf,v)| &\leq L(R)\, \norm{z_1 - z_2}_{L^\infty(\ome)} \norm{\pf}_{H^2(\ome)}^2 \norm{v}_{H^2(\ome)}, \label{eq:lipA2}\\
  |a_{3,h}(z_1;\pf,v) - a_{3,h}(z_2;\pf,v)| &\leq L(R)\, \norm{z_1 - z_2}_{L^\infty(\ome)} |\pf|_{H^2(\ome)} |v|_{H^2(\ome)}, \label{eq:lipA3}
\end{align}
with $L(R) := C_P \max\{(1 + \beta^* c^* C_I^2) L_1(R),\, C_P^2 C_S^2 L_2(R),\, (1 + \beta^* c^* C_I^2) L_3(R)\}$.
\end{lemma}
\begin{proof}
By Lemma~\ref{lem:weights} and Eq.~\eqref{eq:projStabLp} with $\redpol = 0$ and $p =
\infty$, we have for all $\elem \in \grid$ and $i \in \{1,2,3\}$
\begin{equation*}
  \norm{\rho_i(\Pi_0^\elem z_1) - \rho_i(\Pi_0^\elem z_2)}_{L^\infty(\elem)} \leq L_i(R)\, C_P \norm{z_1 - z_2}_{L^\infty(\elem)},
\end{equation*}
and, since Lemma~\ref{lem:weights} also applies to $\beta^{(0)}$ and
$\beta^{(-1)}$, the same bound holds for $\norm{\beta_\elem^{(j)}(z_1) -
\beta_\elem^{(j)}(z_2)}_{L^\infty(\elem)}$, $j \in \{-1,0\}$. Hence each
difference is a form of the same type as in Eqs.~\eqref{eq:a1h}--\eqref{eq:a3h},
with the weights replaced by their differences. The estimates therefore follow
as in the proof of Lemma~\ref{lem:bounded}, with $\rho_{\max}(R)$ replaced by
$L_i(R)\, C_P \norm{z_1 - z_2}_{L^\infty(\ome)}$. For the stabilization terms,
Eq.~\eqref{eq:dofidofi} is linear in $\beta_\elem^{(j)}$, so the difference is
$(\beta_\elem^{(j)}(z_1) - \beta_\elem^{(j)}(z_2))$ multiplied by the unweighted
dofi-dofi sum, which is bounded by $c^* C_I^2 |\pf|_{H^q(\elem)}
|v|_{H^q(\elem)}$ by Eq.~\eqref{eq:stab}; since $\beta^* \geq \beta^{(1)}_\elem
= 1$, this is covered by $L(R)$.
\end{proof}
\subsection{Summary of assumptions}\label{sec:assumptions}
For the remainder of this work, the following standing assumptions are in place:
\begin{enumerate}[label=A\arabic*]
  \item $d=2$ and $\ome$ is a polygon (for simplicity a square) following Assumption~\ref{asm:domain}, so that the
  boundary term in Eq.~\eqref{eq:hessianIBP} vanishes for
  $v\in H^2_N(\ome)$;
  \item the solution $\pf$ of Eq.~\eqref{eq:cch} is sufficiently smooth for
  Eq.~\eqref{eq:continuous} to hold;
  \item the mesh $\grid$ satisfies Assumption~\ref{asm:mesh};
  \item We consider a regularized scheme following
  Assumption.~\ref{asm:regularity}, as in, both the potential and the mobility
  are regularized as in Sec.~\ref{sec:regularization} leading to Lipschitz
  continuous weights $\rho_i$ on bounded solution sets $Z_R$. We further also
  suppose that $\delta_W \geq \delta$;
  \item the discrete space is the $C^1$-C space
  $\funcSpace_h^\ell\subset H^2_N(\ome)$ with $\ell \geq 3$, so
  that all forms are evaluated with global derivatives with $\nabla$ and the Neumann condition
  $\partial_{\mb{n}}\pf|_{\partial\ome}=0$ is imposed strongly;
  \item discrete solutions are uniformly bounded in the sense of
  Assumption~\ref{asm:linfty}, so that the weights $\rho_i(\pf)$ are
  uniformly bounded;
  \item the stabilization satisfies Assumption~\ref{asm:stab}.
\end{enumerate}

\section{Fully discrete scheme and physical laws}\label{sec:fullyDiscrete}
\subsection{Time discretization}
For our time-discretization we consider the time-domain $I_T = [0,T]$ and split
it into $N_T$ equidistant parts of length $\tau$ and denote by $t^n = n \tau$
for $n \in \{0,1,\ldots, N_T\}$ time-evaluations. For simplicity, we also denote
time-dependent variables as $\varphi^n(\cdot) = \varphi(t^n, \cdot)$. \par
For our scheme, we use an Eyre-type convex
splitting~\cite{Eyre:1997,Tierra:2014} of the potential, $W_{\log,\delta_W} =
W_{c} + W_{e}$, with convex part $W_c$ and concave part $W_e$, i.e.,
\begin{align}
  W_{c}''(\pf) &= \frac{\theta}{2}\left(\frac{1}{\max\{\delta_W, 1 + \pf\} } + \frac{1}{\max\{\delta_W, 1 - \pf\}} \right) \geq \frac{\theta}{2}, \label{eq:convex}\\
  W_{e}''(\pf) &= - \theta_c. \label{eq:concave}
\end{align}
The
convex part is treated implicitly and the concave part explicitly for stability~\cite{Eyre:1997}. The mobility
and the stabilization weights are always evaluated at the new time level
$\pf_h^{n+1}$, so that $M_\delta$ compensates the large values of
Eq.~\eqref{eq:convex} near $|\pf| = 1$. Accordingly, $a_{1,h}$ is replaced by
\begin{equation}\label{eq:a1split}
\begin{aligned}
  a_{1,h}^{\mathrm{split}}(\pf_h^{n+1}, \pf_h^n; v) &:= a_{1,h}^{c}(\pf_h^{n+1}; v)
  + \sum_{\elem\in\grid} \innerProdSmall{M_\delta(\Pi_0^\elem \pf_h^{n+1})\, W_e''\, \Pi_1^\elem \pf_h^{n}}{\Pi_1^\elem v}_\elem, \\
  a_{1,h}^{c}(\pf_h^{n+1}; v) &:= \sum_{\elem\in\grid} \Big( \innerProdSmall{M_\delta(\Pi_0^\elem \pf_h^{n+1})\, W_c''(\Pi_0^\elem \pf_h^{n+1})\, \Pi_1^\elem \pf_h^{n+1}}{\Pi_1^\elem v}_\elem \\
  &\qquad\qquad + S^{(0)}_\elem\big((I - \Pi_0^\elem)\pf_h^{n+1},(I - \Pi_0^\elem)v\big) \Big),
\end{aligned}
\end{equation}
while $a_{2,h}$ and $a_{3,h}$ are treated fully implicitly. With an implicit
Euler step, the fully discrete problem reads: given $\pf_h^n \in
\funcSpace_h^\ell$, find $\pf_h^{n+1} \in \funcSpace_h^\ell$ such that
\begin{equation}\label{eq:fullyDiscrete}
  m_h(\pf_h^{n+1} - \pf_h^n, v) + \tau\, a_{1,h}^{\mathrm{split}}(\pf_h^{n+1}, \pf_h^{n}; v) + \tau \sum_{j = 2}^3 a_{j,h}(\pf_h^{n+1}; v) = 0 \qquad \forall v \in \funcSpace_h^\ell.
\end{equation}
\begin{lemma}[Stability for $a_{1,h}^c$]\label{lem:stabilityA1c}
Let $R > 0 $ and $z \in Z_R$. Then the non-linear form $a_{1,h}^c$ for all $v \in V_h^\ell$ satisfies:
\begin{equation}
  a_{1,h}^c(z; v,v) \geq c_1|v|_{H^1(\grid)}^2, \qquad c_1 := \frac{\theta \delta^\kappa}{2^{\kappa+1}}\min\{1, c_*\}.
\end{equation}
\end{lemma}
\begin{proof}
The proof follows the same steps as in Lemma~\ref{lem:stability} for $a_{3,h}$,
but by replacing semi-norms $H^2$ with $H^1$. The lower bound is obtained by
identifying that
\begin{equation}
\min_{z \in Z_R} M_\delta(\Pi^\elem_0 z )W''_{c}(\Pi_0^\elem z) \geq \frac{\theta
\delta^\kappa}{2^{\kappa+1}}
\end{equation}
with $\delta, \delta_W$ from
Assumption~\ref{asm:delta}.
\end{proof}
\begin{remark}[Existence and uniqueness]\label{rem:existence} We refer to
classical results, which primarily only exist for the mixed
form~\cite{Elliott:2000,Barett:1999} for the standard methodology. We note that
Eq.~\eqref{eq:fullyDiscrete} is a nonlinear system. If the coefficients are
frozen at some $z \in Z_R$, the resulting linear problem is uniquely solvable
for every $\tau > 0$, since the bilinear form $m_h + \tau(a^c_{1,h} +
a_{3,h})(z;\cdot,\cdot)$, forming a G\aa rding-type estimate, is coercive by Lemmas.~\ref{lem:stability} and~\ref{lem:stabilityA1c}. The
form $a_{2,h}(\cdot; \pf_h, \pf_h)$ is, however, not sign-definite, and existence and
uniqueness for the full nonlinear problem, e.g., via a fixed-point argument on
$Z_R$ using Lemmas~\ref{lem:bounded}--\ref{lem:lipschitz} under a step size
restriction, is left for future work.
\end{remark}
For the discussion of the numerical experiments in Sec.~\ref{sec:numerics}, we
recall the following definitions, which apply for $\theta_c > \theta$.
\begin{definition}[Binodal points]\label{def:bp}
We refer to the pair $(-\pf_b, \pf_b)$ for $\pf_b \in \R_{> 0}$ as the binodal points, where $\pf_b$ is the unique solution to
\begin{equation}
  W'_{\log}(\pf_b) = 0, \qquad \theta \mathrm{arctanh}(\pf_b) - \theta_c \pf_b = 0,
\end{equation}
over $\R_{> 0}$.
\end{definition}
\begin{definition}[Spinodal points]\label{def:sp}
We refer to the pair $(-\pf_s, \pf_s)$ for $\pf_s \in \R_{> 0}$ as the spinodal
points, where $\pf_s = \sqrt{1 - \theta/\theta_c}$ is the unique positive solution to
\begin{equation}
  W''_{\log}(\pf_s) = 0.
\end{equation}
\end{definition}
\begin{Assumption}[Regularized consistency of $\pf_b$ and $\pf_s$]
Definitions~\ref{def:bp} and~\ref{def:sp} come from the non-regularized theory, and consistent with regularization if:
\begin{equation}
\pf_b, \pf_s \in (-1 + \delta_W, 1 - \delta_W).
\end{equation}
Since $\pf_b$ and $\pf_s$ are computable for the non-regularized problem, we can
pick a $\delta_W$, and thus  $\delta$, to ensure that the binodal $\pf_b$ and
spinodal $\pf_s$ points are not affected by the regularization. Consequently, we
do so for Sec.~\ref{sec:numerics} while also respecting
Assumption~\ref{asm:regularity}.
\end{Assumption}
\subsection{Physical weak laws}\label{sec:weakLaws}
We first state three structural properties of  the weak continuous problem and then
discuss which of them carry over to the fully discrete scheme in
Eq.~\eqref{eq:fullyDiscrete}. Since the regularized potential of
Sec.~\ref{sec:regularization} is used, the Lyapunov functional in
Eq.~\eqref{eq:Lyapunov} is evaluated with the regularized potential $W_{\log, \delta_W}$:
\begin{equation}\label{eq:WlogDelta}
  W_{\log, \delta_W}(\pf) = \frac{\theta}{2}\big(F_{\delta_W}(1+\pf) + F_{\delta_W}(1-\pf)\big) + \frac{\theta_c}{2}(1-\pf^2),
\end{equation}
where
\begin{equation}\label{eq:Fdelta}
  F_{\delta_W}(x) = \begin{cases}
    x\log(x), & x > \delta_W,\\
    \delta_W\log(\delta_W) + \big(\log(\delta_W) + 1\big)(x - \delta_W) + \frac{(x-\delta_W)^2}{2\delta_W}, & x \leq \delta_W,
  \end{cases}
\end{equation}
is the quadratic Taylor expansion of $x \log(x)$ at $x = \delta_W$. Then $F_{\delta_W}
\in C^2(\R)$ with $F_{\delta_W}' = \log_{\delta_W} + 1$, so that the derivatives
$W'_{\log,\delta_W}$ and $W''_{\log,\delta_W}$ of Eq.~\eqref{eq:WlogDelta} are
those of Sec.~\ref{sec:regularization} with the term $1$ cancelled in $W'_{\log, \delta_W}$ due to a chain rule.
\begin{law}[Energy dissipation]\label{law:energyDissipation}
  For a solution $\pf: \Omega_T \to (-1,1)$ of Eq.~\eqref{eq:cch}, we have:
  \begin{equation}
    \partial_t \mathcal{E}[\pf] \leq 0, \qquad \mathcal{E}[\pf(t^{n+1})] \leq \mathcal{E}[\pf(t^n)],
  \end{equation}
  with $t^{n+1} \geq t^n$ and $t^{n+1}, t^n \in I_T$.
\end{law}
\begin{law}[Mass conservation]\label{law:massConservation}
  The total mass $m_\pf := \innerProd{\pf}{1}$ of the phase-field $\pf$ is conserved, i.e.,
  \begin{equation}\label{eq:massConservation}
    \partial_t m_\pf = 0.
  \end{equation}
\end{law}
\begin{law}[Maximum principle]\label{law:maximumPrinciple}
  For the degenerate mobility, i.e., $\delta = 0$, and an initial condition $\pf_0
  \in H^1(\ome)$ with $\norm{\pf_0}_{L^\infty(\ome)} \leq 1$, the solution satisfies
  \begin{equation}\label{eq:maximumPrinciple}
    \norm{\pf(t)}_{L^\infty(\ome)} \leq 1 \qquad \text{for a.e. } t \in I_T,
  \end{equation}
  under the assumptions of~\cite[Theorem 1]{Elliott:2000}.
\end{law}
Mass conservation carries over exactly to the fully discrete scheme.
\begin{lemma}[Discrete mass conservation]\label{lem:mass}
The solution of Eq.~\eqref{eq:fullyDiscrete} satisfies $\int_\ome \pf_h^{n+1} \,
d\ics = \int_\ome \pf_h^n \, d\ics$ for all $0 \leq n < N_T$.
\end{lemma}
\begin{proof}
We test Eq.~\eqref{eq:fullyDiscrete} with $v = 1 \in \funcSpace_h^\ell$. Since
$\Pi_0^\elem 1 = 1$, $\Pi_1^\elem 1 = 0$, $\Pi_2^\elem 1 = 0$, and $(I -
\Pi_0^\elem) 1 = 0$, all terms in $a_{1,h}^{\mathrm{split}}(\pf_h^{n+1},\pf_h^n; 1)$,
$a_{j,h}(\pf_h^{n+1}; 1)$, $j \in \{2,3\}$, and the stabilization in
$m_h$ vanish, so that $\sum_{\elem\in\grid} \int_\elem \Pi_0^\elem(\pf_h^{n+1} - \pf_h^n)
\, d\ics = 0$. The claim follows from $\int_\elem \Pi_0^\elem \varphi \, d\ics =
\int_\elem \varphi \, d\ics$ for $\varphi \in \funcSpace_\elem^\ell$, see
Remark~\ref{rem:projDerivatives}.
\end{proof}
Lemma~\ref{lem:mass} states that mass conservation is preserved in the fully
discrete scheme. Meanwhile, the other two laws are not provably inherited in our
regularized setting. The standard proof of energy dissipation for the discrete
problem tests with the discrete chemical potential $\mu_h$, which is available
for mixed formulations~\cite{Elliott:1989}, but not for the primal formulation
in Eq.~\eqref{eq:fullyDiscrete} and also see the discussion
in~\cite{Silgado:2026}. Discrete energy dissipation is therefore not guaranteed,
neither in the non-conforming setting~\cite{Dedner:2024} nor in the conforming
setting~\cite{Antonietti:2016,Liu:2019}, but it was observed numerically
in~\cite{Dedner:2024}, and we monitor the energy
\begin{equation}
  \mathcal{E}[\pf_h^n] := \sum_{\elem\in\grid}\innerProdSmall{W_{\log, \delta_W}(\Pi_0^\elem \pf_h^n)}{1}_\elem + \frac{\Cn^2}{2} |\Pi_1^\elem \pf_h^n|^2,
\end{equation}
in the experiments for numerical evidence. Without loss of generality, we will retain the symbol $\mathcal{E}$ and take $\We = \Cn$ from Eq.~\eqref{eq:Lyapunov}. \par  The maximum principle in
Law~\ref{law:maximumPrinciple} is a property of the weak continuous degenerate
problem. Fourth-order equations do not satisfy a maximum principle in general,
and neither the regularized problem with $\delta, \delta_W > 0$ nor its
discretization is known to satisfy $\norm{\pf_h^n}_{L^\infty(\ome)} \leq 1$ and
presumed in Eq.~\eqref{eq:Rinfty} for an a priori bound for the stability in
Lemma.~\ref{lem:stability}. This is why only the weaker bound in
Assumption~\ref{asm:linfty} with $C_\infty \geq 1$ is permitted.
\subsection{Numerical observations}
To see if Law~\ref{law:maximumPrinciple} is satisfied, we investigate the absolute maximum time-dependent quantity
\begin{equation}\label{eq:Chinfty}
  C_{h,\infty}^n := \max_{\elem \in \grid} \norm{\Pi_0^\elem \pf_h^n}_{L^\infty(\elem)},
\end{equation}
and we will see that $C_{h,\infty}^n \lessapprox 1$ for $n \in \{0,1,\ldots,
N_T\}$, with a strong dependence on $\theta$, see Figs.~\ref{fig:mergingLaws}
and~\ref{fig:theta}, but also other variables such as $h, \theta, \Cn$ as we
highlight in Ex.~\ref{ex:squareC}. A conditional discrete maximum principle for
the $C^1$-C scheme is left for future work, and only left as numerical evidence
here. Table~\ref{tab:laws} summarizes which properties are proved for the
continuous and the fully discrete VEM problem, and which are only assumed or
observed.
\begin{table}[h!]
  \centering
  \caption{Structural properties of the weak continuous problem and of the fully
  discrete scheme in Eq.~\eqref{eq:fullyDiscrete}.}
  \label{tab:laws}
  \footnotesize
  \begin{tabular}{lll}
    \toprule
    Property & Continuous problem & Fully discrete scheme \\
    \midrule
    Mass conservation & proved (Law~\ref{law:massConservation}) & proved (Lemma~\ref{lem:mass}); \\ & & Observed (Sec.~\ref{sec:qualitative})\\
    \addlinespace
    Energy dissipation & proved (Law~\ref{law:energyDissipation}) & mixed forms~\cite{Liu:2019}; \\
     & & observed$^\star$ (Sec.~\ref{sec:qualitative}) \\
    \addlinespace
    Weakly $|\pf| \leq 1$ & proved$^\dag$ for $\delta, \delta_W \to 0^+$~\cite{Elliott:2000} & a priori $C_\infty \in \R_{>0}$ (Assumption~\ref{asm:linfty}); \\
     & & observed$^\star$ $C^n_{h,\infty} \lessapprox 1$ (Sec.~\ref{sec:qualitative}) \\
    \bottomrule
  \end{tabular}
\end{table}
In Tab.~\ref{tab:laws} we mean by observed$^\star$ that under standard parameter
choices we observe in Sec.~\ref{sec:qualitative}, however,
that this does not necessarily hold unconditionally as we explore in
Ex.~\ref{ex:squareC}. Moreover, proved$^\dag$ also refers to the fact that it
was derived in a mixed formulation and not the same weak regularized problem as
presented here.
\section{Numerical experiments}\label{sec:numerics}
\begin{figure}[htbp]
\centering
\includegraphics[width =0.5\textwidth]{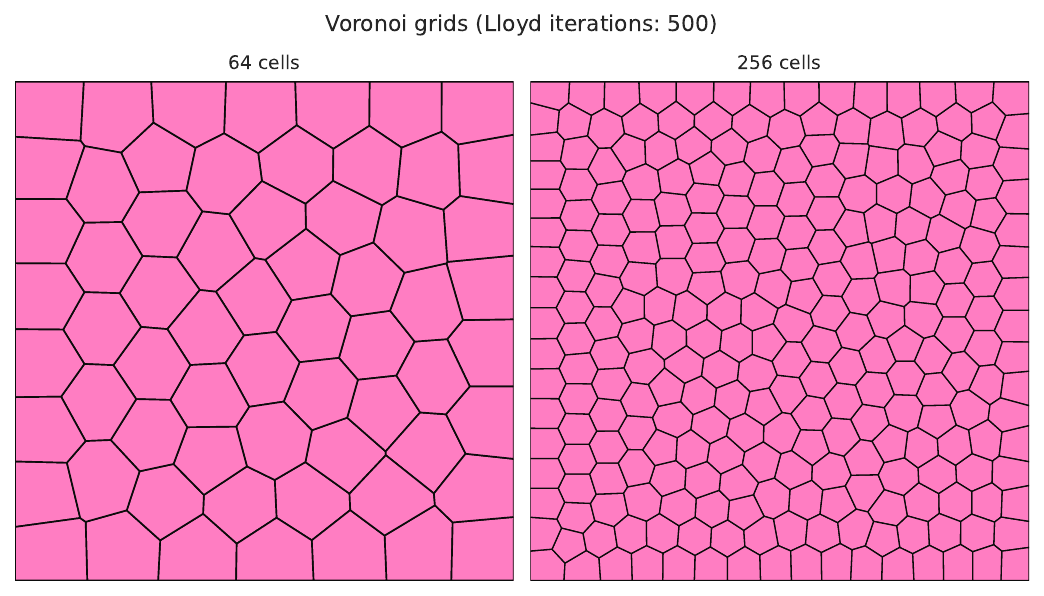}
\caption{Example of a Voronoi mesh.}\label{fig:voronoi}
\end{figure}
\begin{table}[htbp]
  \centering
  \caption{Count of dofs $|\Lambda|$ for the VESs for $N$ cells per direction: $\square$~=~quadrilaterals ($N^2$ cells), $\triangle$~=~triangles ($2N^2$ cells), $\hexagonsym$~=~Voronoi ($N^2$ cells).}
  \label{tab:vem_dofs}
  \footnotesize
  \setlength{\tabcolsep}{2.5pt}
  \begin{tabular}{llrrrrrrrrrrrr}
    \toprule
    & & \multicolumn{3}{c}{$N = 8$} & \multicolumn{3}{c}{$N = 16$} & \multicolumn{3}{c}{$N = 32$} & \multicolumn{3}{c}{$N = 64$} \\
    \cmidrule(lr){3-5} \cmidrule(lr){6-8} \cmidrule(lr){9-11} \cmidrule(lr){12-14}
    Scheme & $\ell$ & $\square$ & $\triangle$ & $\hexagonsym$ & $\square$ & $\triangle$ & $\hexagonsym$ & $\square$ & $\triangle$ & $\hexagonsym$ & $\square$ & $\triangle$ & $\hexagonsym$ \\
    \midrule
    Cells & & 64 & 128 & 64 & 256 & 512 & 256 & 1024 & 2048 & 1024 & 4096 & 8192 & 4096 \\
    \midrule
    \multirow{3}{*}{$C^1$-C} & $2$ & 243 & 243 & 387 & 867 & 867 & 1527 & 3267 & 3267 & 6123 & 12675 & 12675 & 24474 \\
     & $3$ & 387 & 451 & 579 & 1411 & 1667 & 2291 & 5379 & 6403 & 9187 & 20995 & 25091 & 36727 \\
     & $4$ & 739 & 995 & 1027 & 2755 & 3779 & 4075 & 10627 & 14723 & 16339 & 41731 & 58115 & 65329 \\
    \midrule
    \multirow{3}{*}{$C^0$-NC} & $2$ & 225 & 289 & 321 & 833 & 1089 & 1273 & 3201 & 4225 & 5105 & 12545 & 16641 & 20411 \\
     & $3$ & 513 & 705 & 705 & 1921 & 2689 & 2801 & 7425 & 10497 & 11233 & 29185 & 41473 & 44917 \\
     & $4$ & 865 & 1249 & 1153 & 3265 & 4801 & 4585 & 12673 & 18817 & 18385 & 49921 & 74497 & 73519 \\
    \midrule
    \multirow{3}{*}{$C^0C^1$-NC} & $2$ & 369 & 497 & 513 & 1377 & 1889 & 2037 & 5313 & 7361 & 8169 & 20865 & 29057 & 32664 \\
     & $3$ & 657 & 913 & 897 & 2465 & 3489 & 3565 & 9537 & 13633 & 14297 & 37505 & 53889 & 57170 \\
     & $4$ & 1009 & 1457 & 1345 & 3809 & 5601 & 5349 & 14785 & 21953 & 21449 & 58241 & 86913 & 85772 \\
    \bottomrule
  \end{tabular}
\end{table}
To validate our scheme, we perform an experimental order of convergence on
different meshes in~\ref{sec:EOC} and also investigate in
Sec.~\ref{sec:qualitative} qualitatively physical laws from
Sec.~\ref{sec:weakLaws} to give evidence to the unknowns in Tab.~\ref{tab:laws}.
For our meshes, we consider regular isosceles right triangles, regular squares,
and also a Voronoi mesh as found in Fig.~\ref{fig:voronoiInit}. For comparison
with other VES, we also show in Tab.~\ref{tab:vem_dofs} the dofs for our $C^1$-C
space compared to the NC-VES from Remarks.~\ref{rem:C0NC} and~\ref{rem:C0C1nc}.
Without loss of generality, figures presented hereon forward take $\pf_h$ as
representative of  $\Pi_0^\elem \pf_h$ for $\elem \in \grid$ for brevity.
\subsection{Software implementation}\label{sec:software} The numerical
simulations in Section \ref{sec:numerics} are performed using the software
package \dunefem \cite{dunereview:21, dune_v210:25, dunefemdg:21} at version
$2.12$ with its \code{Python} interface~\cite{Dedner:2020}. We utilize the
\texttt{DUNE-VEM} module which has an implementation framework
in~\cite{Dedner:2024b}. For our non-linear problem, we utilize a Newton solver
whose linear system is solved using \texttt{UMFPACK}~\cite{UMFPACK}. To avoid singular issues
in the solver, we pick $\delta = 10^{-5}, \delta_{W} = 10^{-4}$, and $\kappa \in
\{1,2\}$ to validate. Other preconditioner options were not thoroughly tested. The pairing $(\delta, \delta_W)$ is picked arbitrary but
satisfies the requirements in Assumption~\ref{asm:delta}. Note that the
$\delta_W = 10^{-4}$ bound was also studied in~\cite{Chen:2019} for their
regularization of $W_{\log}$. Keeping the ratio $\tfrac{\delta_W}{\delta} = 10$
in mind we tested some other pairings and found that the results are similar, at
least with $\delta_W < 10^{-3}$, but in case $|\pf_h| > 1- \delta_W$
for some $\elem \in \grid$ the scheme might not converge. We also note that the
choice of $\delta$ and $\delta_W$ is a trade-off between stiffness and accuracy,
and we leave a more detailed study of this for future work. \par Since
Eq.~\eqref{eq:fullyDiscrete} is a non-linear degenerate system, we performed a
linearization for the stabilizations $\beta^{j}_\elem(\pf_h^{n+1})$ such that
their coefficients were frozen at the previous Newton iteration. We did not
observe any convergence issues with this approach, but it accelerated some
calculations and thus we proceeded with it. Likewise, the non-linear tolerance
was picked at $\mathrm{TOL} = 10^{-12}$ and found to not cause stagnation. The
same was applied to the $\delta, \delta_W$ pairing, we leave this for future
work to see causality of choosing this time discretization and parametrization.
\subsection{Experimental order of convergence}\label{sec:EOC} We test the scheme
in Eq.~\eqref{eq:fullyDiscrete} on quadrilateral, triangular, and Voronoi
meshes. An example of a Voronoi mesh is shown in Fig.~\ref{fig:voronoi}.
\begin{example}[Trigonometric solution]\label{ex:trig}
Consider $\ome = [0,1]^2$ with $I_T = [0,1]$ and the manufactured solution:
\begin{equation}\label{eq:trig}
  \pf(\mbx, t) = 0.45 + 0.5\cos(2\pi x_1)\cos(2\pi x_2)e^{-0.25t},
\end{equation}
with $\Cn = 0.1$,  $\theta_c = 1$, $\theta = 0.5$, and $\tau
= 0.1$. The initial condition is $\pf_0(\mbx) = \pf(\mbx, 0)$. Note that
$\pf(\mbx, t) \in (-\pf_b(\theta), \pf_b(\theta))$ for $(\mbx, t) \in \Omega
\times I_T$.
\end{example}
We add a forcing term to the right-hand side such that Eq.~\eqref{eq:trig} is
the exact solution using a manufactured solution technique, taking also into
account the Eyre splitting. Consequently, we take $\pf_I(\cdot, t^{n+1}) := \pf(\cdot, t^{n+1})$ by Eq.~\eqref{eq:trig}, and add the forcing term:
\begin{align}
  f(\pf_I(t^{n+1})) &= \partial_t \pf_I(t^{n+1}) - \nabla \cdot (M(\pf_I(t^{n+1}))\nabla(W_c'(\pf_I(t^{n+1})) \notag \\
  &+ W_e'(\pf_I(t^n)) - \Cn^2 \Delta \pf_I(t^{n+1}))),
\end{align}
to the right-hand side of the Eq.~\eqref{eq:fullyDiscrete}. The resulting errors
and EOCs are listed in Tables~\ref{tab:vem_C1_quad}, \ref{tab:vem_C1_tri}, and
\ref{tab:vem_C1_voronoi} for the conforming space $\funcSpace_h^\ell$ on
quadrilateral, triangular, and Voronoi meshes, respectively. For $\ell \geq 3$
the expected rates $\ell+1$, $\ell$, and $\ell-1$ in the $L^2$-, $H^1$-, and
$H^2$-norms are observed on all three mesh types. The case $\ell = 2$ is not
covered by our analysis, see Remark~\ref{rem:ell2}: for the $C^1$-C space we
observe rates $(2,2,1)$ on triangles, rates $(3,2,2)$ on quadrilaterals, i.e., a
superconvergent $H^2$-rate on these structured meshes, and degrading rates on
Voronoi meshes. Furthermore, we also remark that the results are similar for
both studied values of $\kappa$ but that this might be an initial value effect.
In fact, the problem degenerates twice as much with $\kappa = 2$ compared to
$\kappa = 1$, which might alter the results in the limit. However, we leave
those effects for future work.
\begin{table}[htbp]
  \centering
  \caption{Ex.~\ref{ex:trig}: $L^2$, $H^1$ and $H^2$ errors and EOC for the $C^1$-C space on quadrilateral meshes with $\kappa \in \{1, 2\}$,  $\theta = 0.5$, $\Cn = 0.1$, $T = 1$, and 10 time steps.}
  \label{tab:vem_C1_quad}
  \scriptsize
  \begin{tabular}{@{}c@{\hspace{5pt}}r@{\hspace{5pt}}r@{\hspace{3pt}}c@{\hspace{5pt}}r@{\hspace{3pt}}c@{\hspace{5pt}}r@{\hspace{3pt}}c@{\hspace{5pt}}r@{\hspace{3pt}}c@{\hspace{5pt}}r@{\hspace{3pt}}c@{\hspace{5pt}}r@{\hspace{3pt}}c@{}}
    \toprule
    & & \multicolumn{6}{c}{$\kappa = 1$} & \multicolumn{6}{c}{$\kappa = 2$} \\
    \cmidrule(lr){3-8} \cmidrule(lr){9-14}
    & & \multicolumn{2}{c}{$L^2$} & \multicolumn{2}{c}{$H^1$} & \multicolumn{2}{c}{$H^2$} & \multicolumn{2}{c}{$L^2$} & \multicolumn{2}{c}{$H^1$} & \multicolumn{2}{c}{$H^2$} \\
    \cmidrule(lr){3-4} \cmidrule(lr){5-6} \cmidrule(lr){7-8} \cmidrule(lr){9-10} \cmidrule(lr){11-12} \cmidrule(lr){13-14}
    $\ell$ & $N$ & Error & EOC & Error & EOC & Error & EOC & Error & EOC & Error & EOC & Error & EOC \\
    \midrule
    \multirow{4}{*}{$2$} & 8 & 1.12e-3 & -- & 3.72e-2 & -- & 8.69e-1 & -- & 1.08e-3 & -- & 3.81e-2 & -- & 8.96e-1 & -- \\
    & 16 & 1.02e-4 & 3.45 & 8.98e-3 & 2.05 & 2.12e-1 & 2.04 & 9.70e-5 & 3.48 & 9.03e-3 & 2.08 & 2.14e-1 & 2.06 \\
    & 32 & 1.13e-5 & 3.17 & 2.24e-3 & 2.00 & 5.27e-2 & 2.01 & 1.12e-5 & 3.12 & 2.24e-3 & 2.01 & 5.28e-2 & 2.02 \\
    & 64 & 1.37e-6 & 3.05 & 5.59e-4 & 2.00 & 1.32e-2 & 2.00 & 1.36e-6 & 3.04 & 5.60e-4 & 2.00 & 1.32e-2 & 2.00 \\
    \cmidrule(lr){1-14}
    \multirow{4}{*}{$3$} & 8 & 1.14e-3 & -- & 2.63e-2 & -- & 8.53e-1 & -- & 1.11e-3 & -- & 2.83e-2 & -- & 8.80e-1 & -- \\
    & 16 & 6.48e-5 & 4.13 & 3.29e-3 & 3.00 & 2.11e-1 & 2.01 & 6.73e-5 & 4.05 & 3.58e-3 & 2.98 & 2.13e-1 & 2.04 \\
    & 32 & 4.04e-6 & 4.00 & 3.97e-4 & 3.05 & 5.26e-2 & 2.00 & 4.48e-6 & 3.91 & 4.13e-4 & 3.12 & 5.28e-2 & 2.02 \\
    & 64 & 2.53e-7 & 4.00 & 4.89e-5 & 3.02 & 1.32e-2 & 2.00 & 2.85e-7 & 3.97 & 4.94e-5 & 3.06 & 1.32e-2 & 2.00 \\
    \cmidrule(lr){1-14}
    \multirow{4}{*}{$4$} & 8 & 9.14e-5 & -- & 6.20e-3 & -- & 1.52e-1 & -- & 1.54e-4 & -- & 9.77e-3 & -- & 2.16e-1 & -- \\
    & 16 & 2.68e-6 & 5.09 & 3.09e-4 & 4.33 & 1.58e-2 & 3.27 & 4.48e-6 & 5.10 & 5.11e-4 & 4.26 & 2.17e-2 & 3.32 \\
    & 32 & 9.43e-8 & 4.83 & 2.04e-5 & 3.92 & 1.76e-3 & 3.17 & 1.58e-7 & 4.82 & 3.39e-5 & 3.91 & 2.04e-3 & 3.41 \\
    & 64 & 3.15e-9 & 4.91 & 1.34e-6 & 3.93 & 2.11e-4 & 3.06 & 5.31e-9 & 4.90 & 2.25e-6 & 3.92 & 2.21e-4 & 3.20 \\
    \bottomrule
  \end{tabular}
\end{table}
\begin{table}[htbp]
  \centering
  \caption{$L^2$, $H^1$ and $H^2$ errors and EOC for the $C^1$-C space on triangular meshes; setting as in Table~\ref{tab:vem_C1_quad}.}
  \label{tab:vem_C1_tri}
  \scriptsize
  \begin{tabular}{@{}c@{\hspace{5pt}}r@{\hspace{5pt}}r@{\hspace{3pt}}c@{\hspace{5pt}}r@{\hspace{3pt}}c@{\hspace{5pt}}r@{\hspace{3pt}}c@{\hspace{5pt}}r@{\hspace{3pt}}c@{\hspace{5pt}}r@{\hspace{3pt}}c@{\hspace{5pt}}r@{\hspace{3pt}}c@{}}
    \toprule
    & & \multicolumn{6}{c}{$\kappa = 1$} & \multicolumn{6}{c}{$\kappa = 2$} \\
    \cmidrule(lr){3-8} \cmidrule(lr){9-14}
    & & \multicolumn{2}{c}{$L^2$} & \multicolumn{2}{c}{$H^1$} & \multicolumn{2}{c}{$H^2$} & \multicolumn{2}{c}{$L^2$} & \multicolumn{2}{c}{$H^1$} & \multicolumn{2}{c}{$H^2$} \\
    \cmidrule(lr){3-4} \cmidrule(lr){5-6} \cmidrule(lr){7-8} \cmidrule(lr){9-10} \cmidrule(lr){11-12} \cmidrule(lr){13-14}
    $\ell$ & $N$ & Error & EOC & Error & EOC & Error & EOC & Error & EOC & Error & EOC & Error & EOC \\
    \midrule
    \multirow{4}{*}{$2$} & 8 & 4.59e-3 & -- & 4.79e-2 & -- & 1.44e+0 & -- & 1.84e-2 & -- & 1.01e-1 & -- & 1.53e+0 & -- \\
    & 16 & 1.33e-3 & 1.79 & 1.19e-2 & 2.01 & 6.61e-1 & 1.12 & 6.12e-3 & 1.59 & 3.19e-2 & 1.67 & 6.82e-1 & 1.16 \\
    & 32 & 3.46e-4 & 1.94 & 2.97e-3 & 2.00 & 3.23e-1 & 1.03 & 1.66e-3 & 1.88 & 8.59e-3 & 1.90 & 3.26e-1 & 1.07 \\
    & 64 & 8.75e-5 & 1.98 & 7.43e-4 & 2.00 & 1.60e-1 & 1.01 & 4.24e-4 & 1.97 & 2.19e-3 & 1.97 & 1.61e-1 & 1.02 \\
    \cmidrule(lr){1-14}
    \multirow{4}{*}{$3$} & 8 & 4.22e-3 & -- & 5.25e-2 & -- & 8.78e-1 & -- & 1.23e-2 & -- & 7.73e-2 & -- & 9.61e-1 & -- \\
    & 16 & 3.57e-4 & 3.56 & 8.24e-3 & 2.67 & 2.89e-1 & 1.60 & 9.14e-4 & 3.75 & 9.38e-3 & 3.04 & 2.96e-1 & 1.70 \\
    & 32 & 2.57e-5 & 3.80 & 1.15e-3 & 2.84 & 8.41e-2 & 1.78 & 6.20e-5 & 3.88 & 1.22e-3 & 2.94 & 8.48e-2 & 1.80 \\
    & 64 & 1.71e-6 & 3.91 & 1.50e-4 & 2.94 & 2.24e-2 & 1.91 & 3.97e-6 & 3.96 & 1.53e-4 & 3.00 & 2.25e-2 & 1.92 \\
    \cmidrule(lr){1-14}
    \multirow{4}{*}{$4$} & 8 & 4.39e-5 & -- & 3.75e-3 & -- & 1.24e-1 & -- & 2.76e-4 & -- & 5.41e-3 & -- & 1.59e-1 & -- \\
    & 16 & 1.12e-6 & 5.30 & 2.02e-4 & 4.21 & 1.57e-2 & 2.99 & 6.70e-6 & 5.37 & 3.38e-4 & 4.00 & 2.10e-2 & 2.92 \\
    & 32 & 3.54e-8 & 4.98 & 1.28e-5 & 3.99 & 1.98e-3 & 2.98 & 9.77e-8 & 6.10 & 2.18e-5 & 3.96 & 2.70e-3 & 2.96 \\
    & 64 & 1.10e-9 & 5.01 & 7.92e-7 & 4.01 & 2.48e-4 & 3.00 & 2.18e-9 & 5.49 & 1.35e-6 & 4.01 & 3.39e-4 & 2.99 \\
    \bottomrule
  \end{tabular}
\end{table}
\begin{table}[htbp]
  \centering
  \caption{$L^2$, $H^1$ and $H^2$ errors and EOC for the $C^1$-C space on Voronoi meshes; setting as in Table~\ref{tab:vem_C1_quad}.}
  \label{tab:vem_C1_voronoi}
  \scriptsize
  \begin{tabular}{@{}c@{\hspace{5pt}}r@{\hspace{5pt}}r@{\hspace{3pt}}c@{\hspace{5pt}}r@{\hspace{3pt}}c@{\hspace{5pt}}r@{\hspace{3pt}}c@{\hspace{5pt}}r@{\hspace{3pt}}c@{\hspace{5pt}}r@{\hspace{3pt}}c@{\hspace{5pt}}r@{\hspace{3pt}}c@{}}
    \toprule
    & & \multicolumn{6}{c}{$\kappa = 1$} & \multicolumn{6}{c}{$\kappa = 2$} \\
    \cmidrule(lr){3-8} \cmidrule(lr){9-14}
    & & \multicolumn{2}{c}{$L^2$} & \multicolumn{2}{c}{$H^1$} & \multicolumn{2}{c}{$H^2$} & \multicolumn{2}{c}{$L^2$} & \multicolumn{2}{c}{$H^1$} & \multicolumn{2}{c}{$H^2$} \\
    \cmidrule(lr){3-4} \cmidrule(lr){5-6} \cmidrule(lr){7-8} \cmidrule(lr){9-10} \cmidrule(lr){11-12} \cmidrule(lr){13-14}
    $\ell$ & $N$ & Error & EOC & Error & EOC & Error & EOC & Error & EOC & Error & EOC & Error & EOC \\
    \midrule
    \multirow{4}{*}{$2$} & 8 & 6.97e-3 & -- & 4.58e-1 & -- & 2.01e+0 & -- & 1.25e-2 & -- & 8.02e-1 & -- & 3.32e+0 & -- \\
    & 16 & 1.93e-4 & 5.18 & 2.25e-2 & 4.34 & 2.99e-1 & 2.75 & 5.69e-4 & 4.46 & 2.54e-2 & 4.98 & 3.31e-1 & 3.33 \\
    & 32 & 2.66e-5 & 2.86 & 3.32e-3 & 2.76 & 1.11e-1 & 1.43 & 8.54e-5 & 2.74 & 3.35e-3 & 2.92 & 1.13e-1 & 1.55 \\
    & 64 & 4.61e-6 & 2.53 & 7.49e-4 & 2.15 & 5.05e-2 & 1.13 & 8.26e-6 & 3.37 & 7.53e-4 & 2.15 & 5.07e-2 & 1.16 \\
    \cmidrule(lr){1-14}
    \multirow{4}{*}{$3$} & 8 & 1.63e-2 & -- & 1.03e+0 & -- & 2.25e+0 & -- & 2.95e-2 & -- & 1.92e+0 & -- & 4.38e+0 & -- \\
    & 16 & 2.60e-4 & 5.97 & 3.41e-2 & 4.91 & 2.02e-1 & 3.48 & 3.88e-4 & 6.25 & 4.58e-2 & 5.39 & 2.19e-1 & 4.32 \\
    & 32 & 6.53e-6 & 5.31 & 1.70e-3 & 4.33 & 4.57e-2 & 2.14 & 1.02e-5 & 5.25 & 2.27e-3 & 4.33 & 4.66e-2 & 2.23 \\
    & 64 & 2.91e-7 & 4.49 & 1.43e-4 & 3.57 & 1.13e-2 & 2.02 & 4.57e-7 & 4.48 & 1.95e-4 & 3.54 & 1.14e-2 & 2.03 \\
    \cmidrule(lr){1-14}
    \multirow{4}{*}{$4$} & 8 & 1.17e-2 & -- & 8.55e-1 & -- & 1.53e+0 & -- & 2.82e-2 & -- & 2.05e+0 & -- & 3.68e+0 & -- \\
    & 16 & 1.26e-4 & 6.53 & 1.82e-2 & 5.55 & 5.76e-2 & 4.73 & 2.04e-4 & 7.11 & 2.93e-2 & 6.13 & 9.10e-2 & 5.34 \\
    & 32 & 2.67e-6 & 5.56 & 7.61e-4 & 4.58 & 5.70e-3 & 3.34 & 4.31e-6 & 5.56 & 1.22e-3 & 4.58 & 8.96e-3 & 3.35 \\
    & 64 & 7.92e-8 & 5.08 & 4.54e-5 & 4.07 & 7.13e-4 & 3.00 & 1.35e-7 & 5.00 & 7.71e-5 & 3.99 & 1.16e-3 & 2.95 \\
    \bottomrule
  \end{tabular}
\end{table}
\FloatBarrier

\FloatBarrier \subsection{Qualitative analysis}\label{sec:qualitative} In the
 following examples we use $\ell \in \{2,3,4\}$ and monitor the free energy
 $\mathcal{E}[\pf_h^n]$, the relative mass deviation, and the range of $\pf_h^n$
 on Voronoi, quadrilateral, and triangular meshes, together with the binodal
 $\pf_b(\theta)$ and spinodal points $\pf_s(\theta)$ from Def.~\ref{def:bp}
 and~\ref{def:sp}, respectively. For the meshes in this sections, we consider
 $64 \times 64$ quads and triangles, and $64^2$ voronoi elements unless
 otherwise stated.
\begin{example}[Merging bubbles]\label{ex:merging} Consider the domain $\ome =
[0,1]^2$ with $I_T = [0,0.8]$ and the initial profile
\begin{equation}\label{eq:mergingProfile}
    \pf(\mbx,0) = 0.999\left(2\min\left\{\left(1 + 2^{-1}\sum_{j=1}^{2} \tanh\left(\frac{r
- \norm{ \mathbf{x} - \mathbf{c}_j}}{\sqrt{2}\Cn}\right)
\right),1\right\} - 1\right),
\end{equation}
where $r = 0.2$ is the droplet radius, with
central points $\mathbf{c}_1 = (0.3, 0.5)^T$ and $\mathbf{c}_2 = (0.7, 0.5)^T$, $\Cn = \frac{1}{64}$, $\theta = \frac{1}{2}$, $\theta_c = 1$, and $\tau = 4 \cdot 10^{-3}$.
\end{example}
\begin{figure}[htbp]
\includegraphics[width=0.995\textwidth]{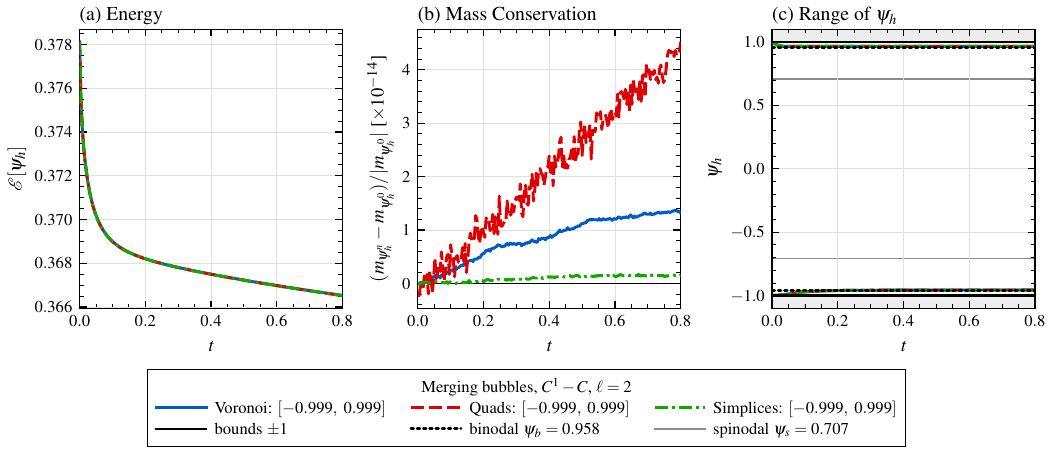}
\caption{Ex.~\ref{ex:merging}: $C^1$-C with $\ell = 2$, $T = 0.8$.}\label{fig:mergingLaws2}
\end{figure}
\begin{figure}[htbp]
\includegraphics[width=0.995\textwidth]{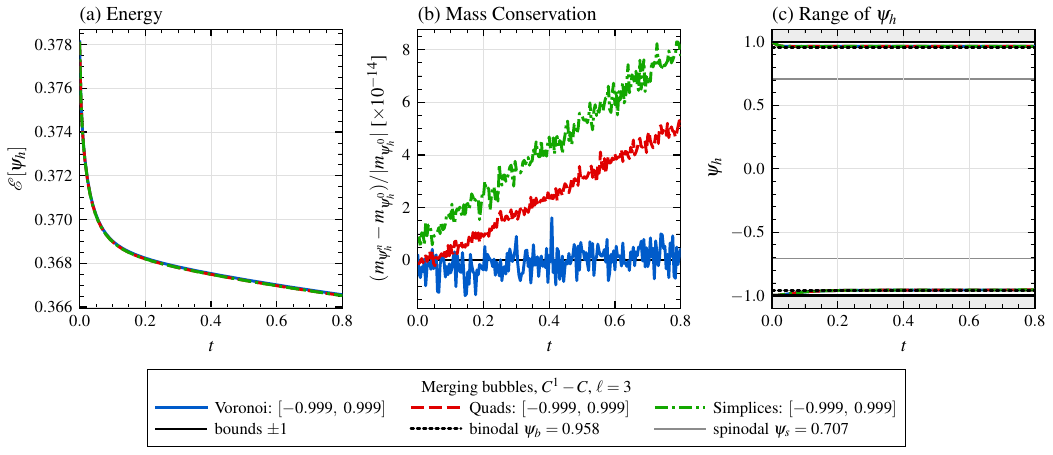}
\caption{Ex.~\ref{ex:merging}: $C^1$-C with $\ell = 3$, $T = 0.8$.}\label{fig:mergingLaws}
\end{figure}
\begin{figure}[htbp]
\includegraphics[width=0.995\textwidth]{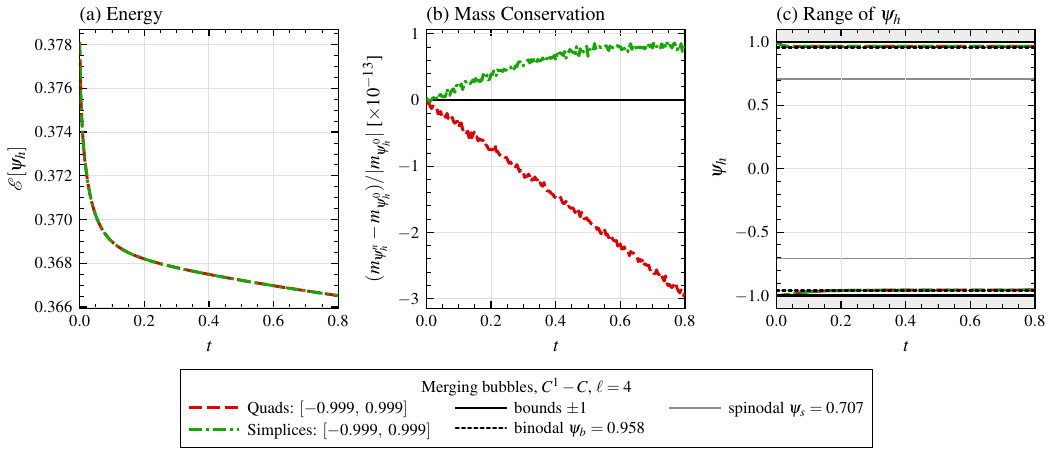}
\caption{Ex.~\ref{ex:merging}: $C^1$-C with $\ell = 4$, $T = 0.8$.}\label{fig:mergingLaws4}
\end{figure}
\begin{figure}[htbp]
\centering
\includegraphics[width=0.5\textwidth]{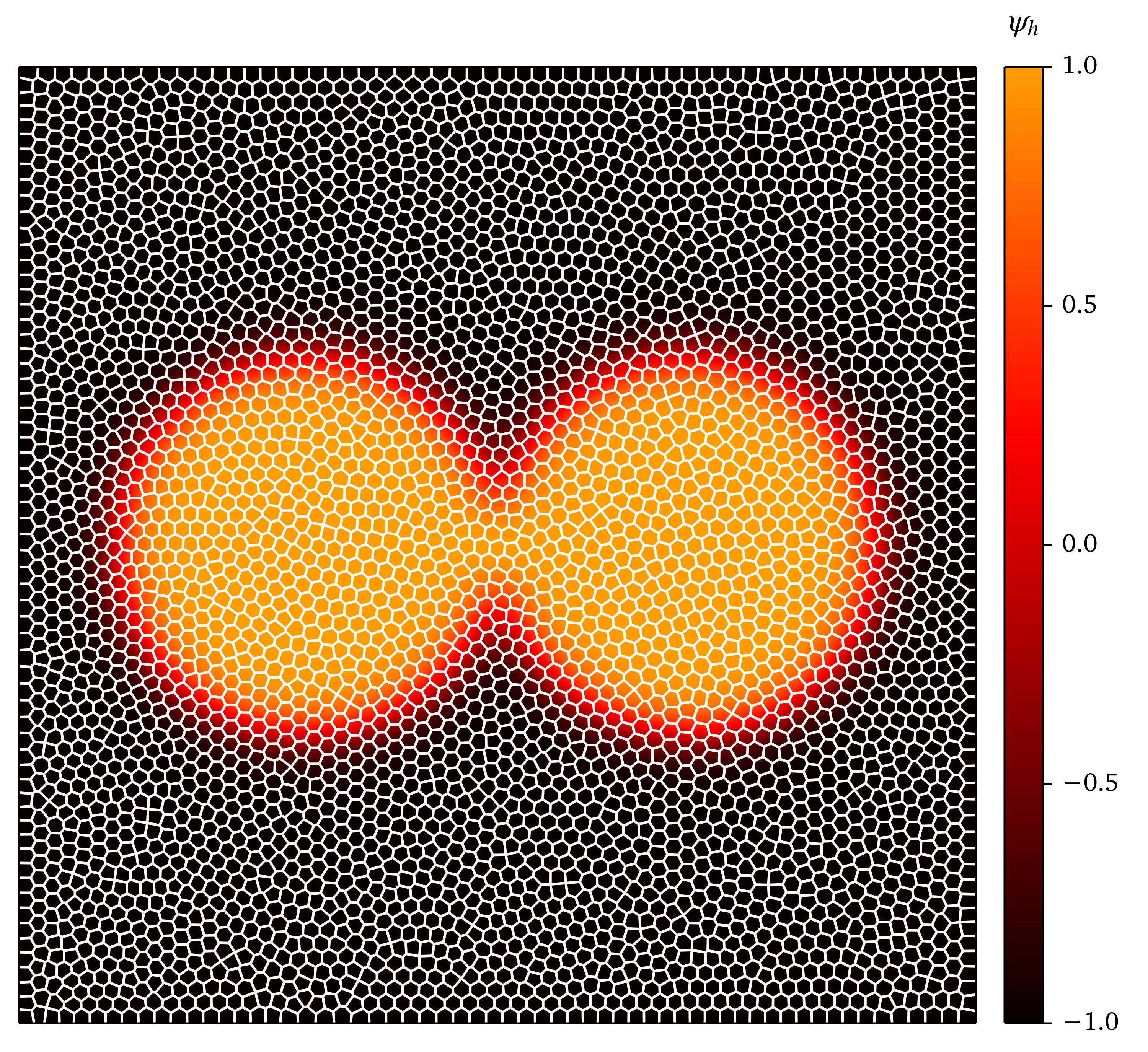}
\caption{Eq.~\eqref{eq:mergingProfile} on Voronoi mesh with $C^1$-C and $\ell = 3$, initial value interpolation.}\label{fig:voronoiInit}
\end{figure}
The results are shown in Fig.~\ref{fig:mergingLaws2}--\ref{fig:mergingLaws4}
with also the initial values in Fig.~\ref{fig:voronoiInit} for the $C^1$-C space
with a Voronoi mesh for $\ell \in \{2,3\}$. The $\ell = 4$ case is not shown
here with Voronoi meshes. The discrete energy decreases monotonically in all
cases, although this is not guaranteed by the scheme, see
Sec.~\ref{sec:weakLaws}. The relative mass deviation stays below $10^{-13}$, in
agreement with Lemma~\ref{lem:mass}. The range of $\pf_h$ starts at $\pm 0.999$
from the initial data and relaxes towards the binodal points $\pm\pf_b$, so that
$C_{h,\infty} < 1$ in this example.
\begin{example}[Influence of $\theta$]\label{ex:theta}
Consider the same problem as in Ex.~\ref{ex:merging} with $I_T = [0,2]$ and
$\theta = 0.375 + n\Delta \theta$, $\Delta \theta = \tfrac{1}{6}\big(\tfrac{2}{3} - 0.375\big)$, for $n \in \{0,1,2,3,4,5,6\}$.
\end{example}
\begin{figure}[htbp]
\centering
\includegraphics[width = 0.95\textwidth]{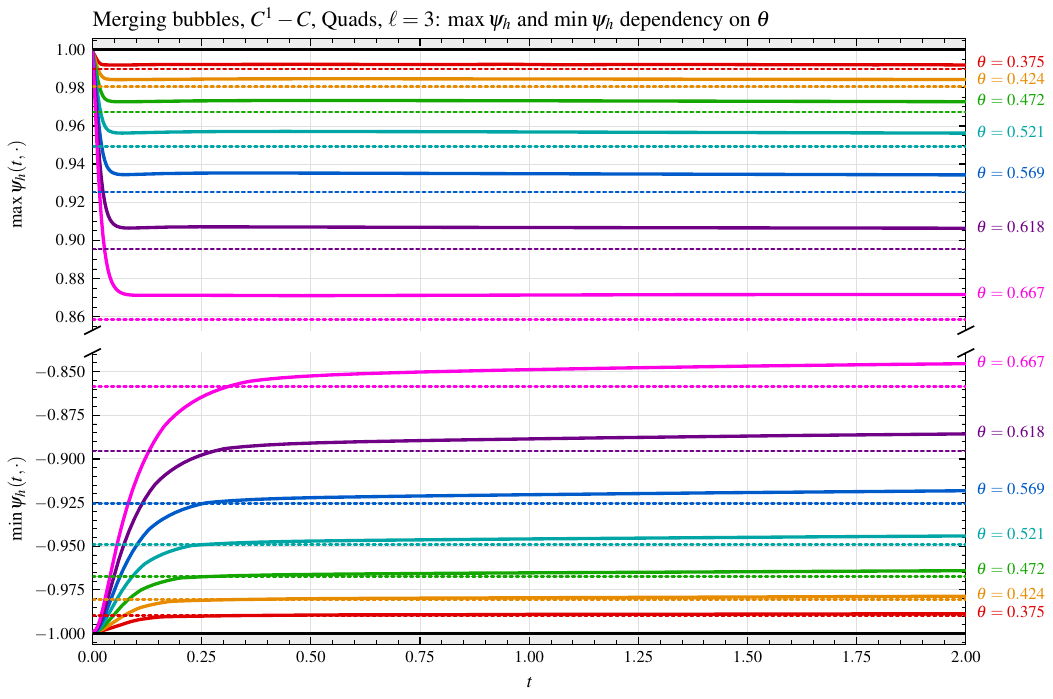}
\caption{Ex.~\ref{ex:theta}: $\max \pf_h$ and $\min \pf_h$ over time on
quadrilateral meshes, showing that $C^n_{h,\infty}$ in Eq.~\eqref{eq:Chinfty} depends on $\theta$.} \label{fig:theta}
\end{figure}
\begin{table}[h]
  \centering
  \caption{Ex.~\ref{ex:theta}: binodal point $\pf_b(\theta)$ and the extrema of
    $\pf_h$ at $t = T$ on quadrilateral meshes.}
  \label{tab:theta}
  \footnotesize
  \begin{tabular}{cccc}
    \toprule
    $\theta$ & $\pf_b$ & $\max \pf_h^{N_T}$ & $\min \pf_h^{N_T}$ \\
    \midrule
$0.375$ & $0.9899$ & $0.9919$ & $-0.9886$ \\
$0.424$ & $0.9807$ & $0.9843$ & $-0.9787$ \\
$0.472$ & $0.9673$ & $0.9727$ & $-0.9640$ \\
$0.521$ & $0.9491$ & $0.9562$ & $-0.9441$ \\
$0.569$ & $0.9254$ & $0.9343$ & $-0.9183$ \\
$0.618$ & $0.8954$ & $0.9064$ & $-0.8857$ \\
$0.667$ & $0.8585$ & $0.8717$ & $-0.8455$ \\
    \bottomrule
  \end{tabular}
\end{table}
Fig.~\ref{fig:theta} and Tab.~\ref{tab:theta} shows that at $t = 2$, the
extremas of $\pf_h^{N_T}$ comes close to $\pf_b(\theta)$. As also noted in
Tab.~\ref{tab:theta} when $\theta$ decreases, $\pf_b$ moves towards $1$, and so
does $\norm{\pf_h(2)}_{L^\infty(\ome)}$, while it stays below $1$ in all cases
studied. Of interest is to find that normed phase-field
$||\pf_h||_{L^\infty(\grid)}$ approach the value of the binodal $\pf_b(\theta)$
and as such recommendation to assure no over- or undershoots by means of fixing
the ratio $\theta/ \theta_c$, which may occur in for instance the polynomic
formulation $W_{\mathrm{poly}}$. However, we later also show in
Sec.~\ref{sec:failure} that there are further dependencies.
\begin{example}[Square]\label{ex:square}
Consider $\ome = [0,1]^2$ with $I_T = [0, 0.6]$ and the initial condition
\begin{equation}
  \pf_0(\mbx) = 0.3 + 0.12\, s(x_1)\, s(x_2),
\end{equation}
where
\begin{equation}
  s(r) = \frac{1}{2}\left( \tanh\!\left(\frac{r - 0.3}{\sqrt{2}\,\Cn}\right)
                         - \tanh\!\left(\frac{r - 0.7}{\sqrt{2}\,\Cn}\right) \right).
\end{equation}
 This is a smoothed indicator of the square from~\cite[Sec. 5.1]{Wells:2006}
with $\tilde{\ome} = [0.3, 0.7]^2$ such that $\pf_0 \approx 0.42$ in $\tilde{\ome}$ and $\pf_0 \approx 0.3$
outside, with a transition layer of width $\sqrt{2}\,\Cn$ across $\partial\tilde{\ome}$.
The smoothing avoids the over- and undershoots that interpolating a discontinuous
initial value into the (continuous) discrete spaces would cause. We pick $\Cn = 0.02$,
$\theta = \frac{1}{2}$, $\theta_c = 1$, and $\tau = 2 \cdot 10^{-3}$.
\end{example}
\begin{figure}[htbp]
\includegraphics[width=0.95\textwidth]{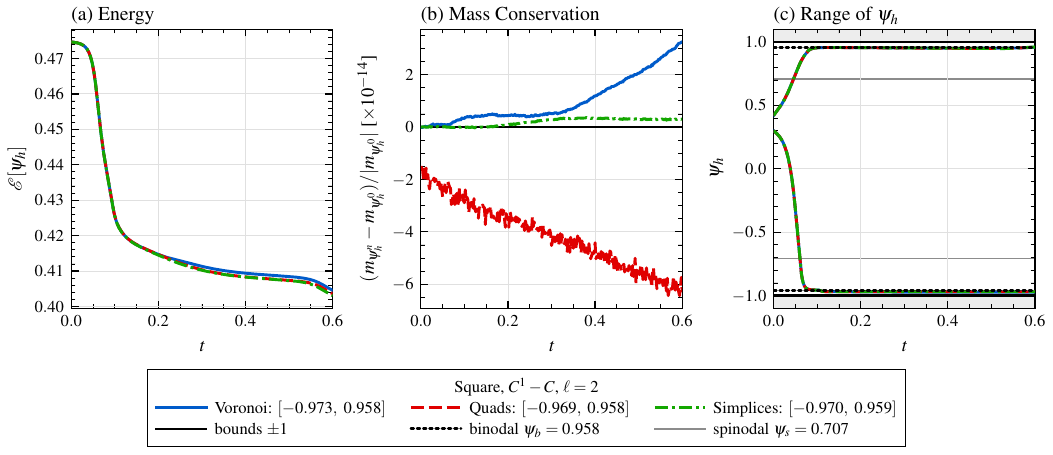}
\caption{Ex.~\ref{ex:square}: $C^1$-C with $\ell = 2$ and $T = 0.6$.}\label{fig:squareC1p2}
\end{figure}
\begin{figure}[htbp]
\includegraphics[width=0.95\textwidth]{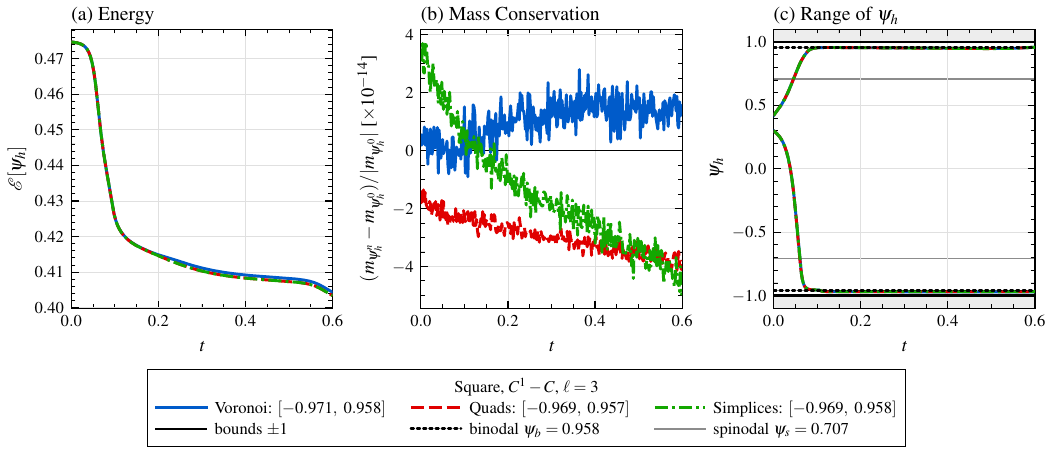}
\caption{Ex.~\ref{ex:square}: $C^1$-C with $\ell = 3$ and $T = 0.6$.}\label{fig:squareC1}
\end{figure}
\begin{figure}[htbp]
\includegraphics[width=0.95\textwidth]{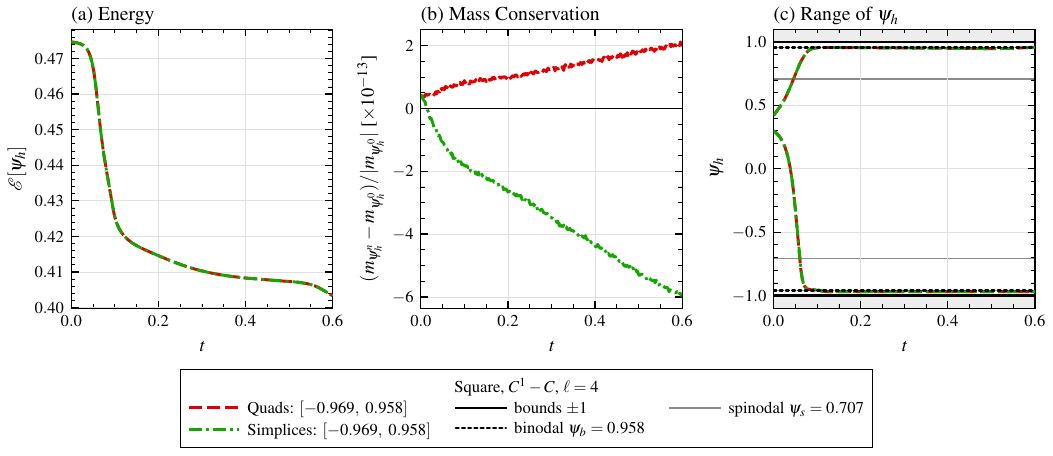}
\caption{Ex.~\ref{ex:square}: $C^1$-C with $\ell = 4$ and $T = 0.6$.}\label{fig:squareC1p4}
\end{figure}
\begin{example}[Spinodal decomposition]\label{ex:sd}
Consider $\ome = [0,1]^2$ with $I_T = [0,0.4]$ and initial data $\pf_0(\mbx) =
0.3 + \sigma(\mbx)$, where $\sigma$ is piecewise constant on $\grid$ with values
drawn independently from the uniform distribution $\mathcal{U}[-0.01, 0.01]$. We
pick $\Cn = 0.02$, $\theta = \frac{1}{2}$, $\theta_c = 1$, and $\tau = 10^{-3}$.
\end{example}
\begin{figure}[htbp]
\includegraphics[width=0.95\textwidth]{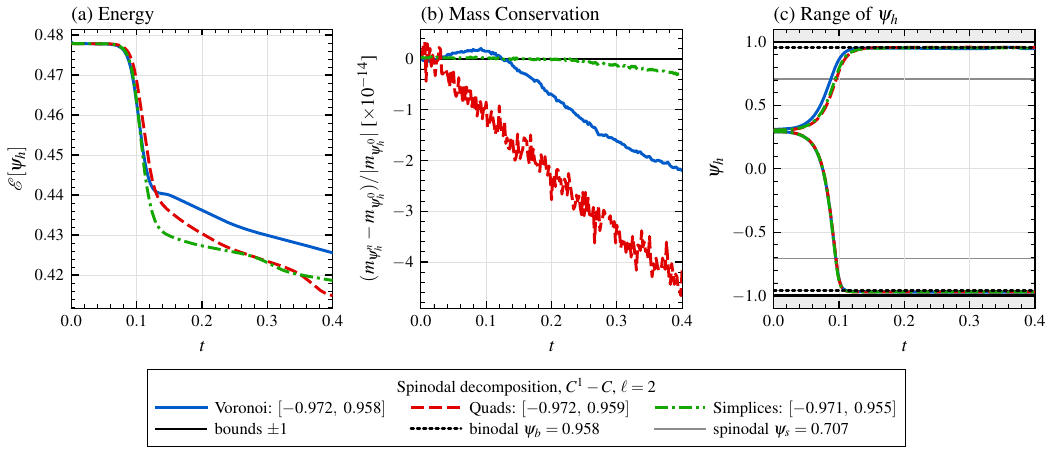}
\caption{Ex.~\ref{ex:sd}: $C^1$-C with $T = 0.4$.}\label{fig:randomC1p2}
\end{figure}
\begin{figure}[htbp]
\includegraphics[width=0.95\textwidth]{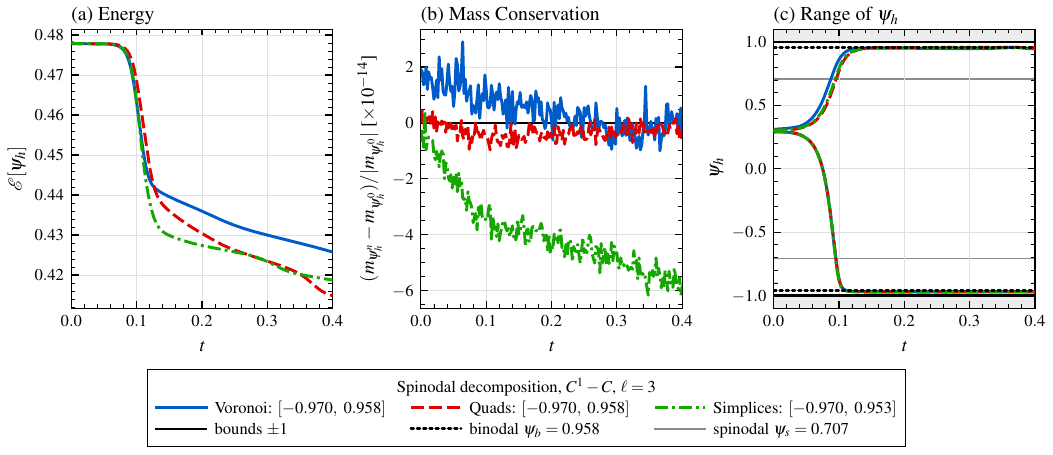}
\caption{Ex.~\ref{ex:sd}: $C^1$-C with $T = 0.4$.}\label{fig:randomC1}
\end{figure}
\begin{figure}[htbp]
\includegraphics[width=0.95\textwidth]{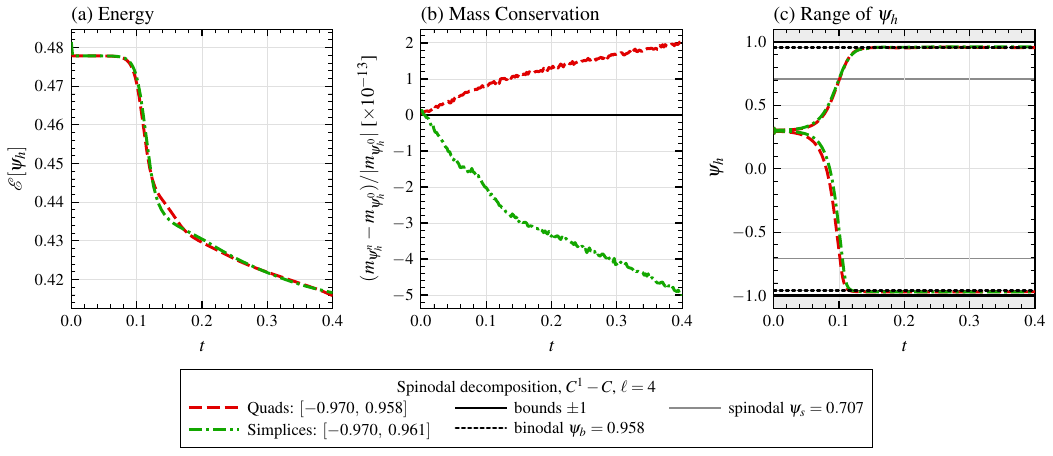}
\caption{Ex.~\ref{ex:sd}: $C^1$-C with $T = 0.4$.}\label{fig:randomC1p4}
\end{figure}
\begin{figure}[htbp]
  \includegraphics[width=0.95\textwidth]{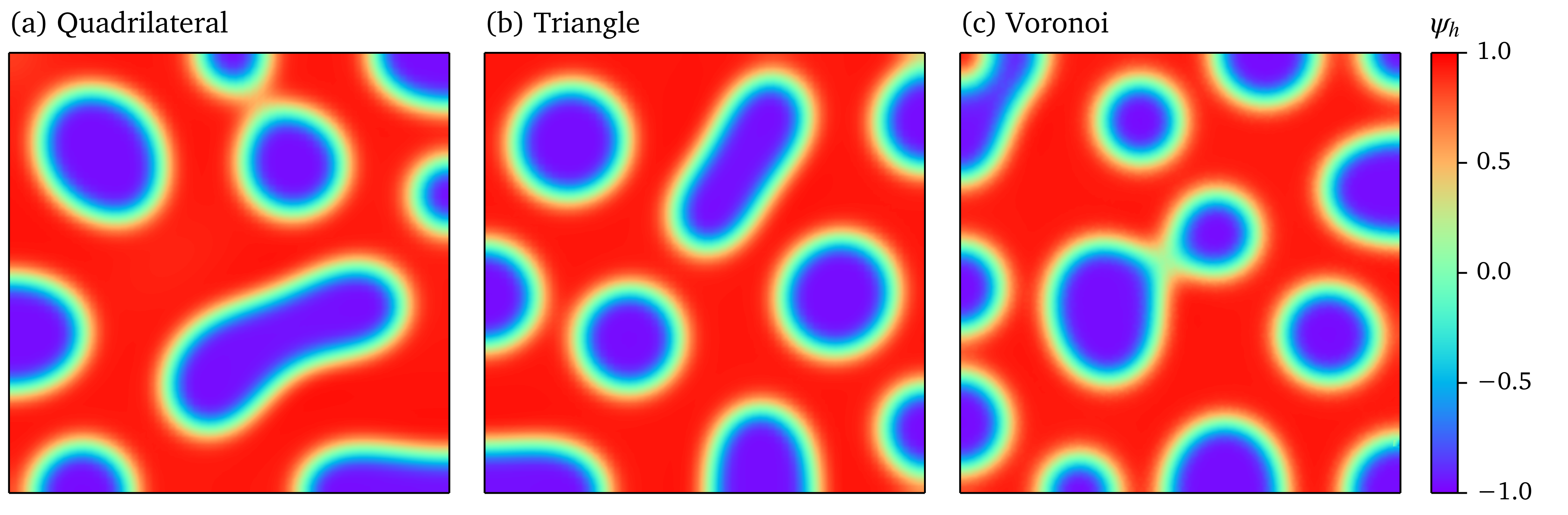}
\caption{Ex.~\ref{ex:sd}: phase-field $\pf_h^{N_T}$ with $C^1$-C and $\ell = 3$ on the three mesh types.}\label{fig:randomSnapshots}
\end{figure}
In both Ex.~\ref{ex:square} and Ex.~\ref{ex:sd}, the initial data lies inside
the spinodal region $|\pf| < \pf_s \approx 0.707$, and the phases separate
towards the binodal points, see Figs.~\ref{fig:squareC1p2}--\ref{fig:randomC1p4}.
For the $C^1$-C space, the energy decreases on all meshes, the relative mass
deviation stays of the order of $10^{-13}$ (except for the Voronoi case in in
Figs.~\ref{fig:squareC1p2} and~\ref{fig:randomC1p2} with $\ell = 2$, but still insignificant), and $C^{N_T}_{h,\infty}
\approx 0.958$. The curves in Figs.~\ref{fig:randomC1p2}--\ref{fig:randomC1p4}
differ slightly between the mesh types, as can be seen by the end-result in Fig.~\ref{fig:randomSnapshots}. This is only due to the initialization:
we use the same seed for all runs on the same mesh, but since the element-wise
random values differ between meshes, so does the initial data. A similar
observation was made in~\cite{Dedner:2024}.
\subsection{Scheme sensitivity}
\begin{example}[Square on coarse grid]\label{ex:squareC} Consider the same
set-up as Ex.~\ref{ex:square} but on a coarse uniform quadrilateral or
triangular mesh and variable $h_\elem, \Cn, \ell, \theta$. But, the initial
conditions in Ex.~\ref{ex:square} are fixed at $\Cn^\star = 0.02$ while $\Cn$ in
Eq.~\eqref{eq:fullyDiscrete} is modified.
\end{example}
We consider Ex.~\ref{ex:squareC} to investigate the following:
\begin{enumerate}[label=(Q\arabic*)]
  \item Does $C_{h,\infty}^n \leq 1$ depend on the choice of $h, \Cn, \ell, \theta$ and on the mesh-type?\label{Q:failure}
  \item Do the results of Secs.~\ref{sec:qualitative} and~\ref{sec:failure} hold for the NC-VES setting?\label{Q:NC}
\end{enumerate}
Case~\ref{Q:NC} will only be considered in the qualitatively weakest setting
from the results in Sec.~\ref{sec:failure} to evaluate if the setting is
transferable to the NC-VES. Meanwhile, Case~\ref{Q:failure} is used to see if some parameter choices can be softened to generalize the numerical observations in~\ref{sec:qualitative} also for other cases. \subsubsection{$h, \Cn, \ell, \theta$ dependence of
$C_{h,\infty}$}\label{sec:failure} For simplicity we only consider
case~\ref{Q:failure} on structured triangles and quadrilaterals and the voronoi
mesh is too irregular. On the structured quadrilateral or triangular mesh in
Sec.~\ref{sec:qualitative} we have
\begin{equation}
  \Cn < \frac{\sqrt{2}}{ N} = h_\elem,
\end{equation}
and as $h_\elem = h$ the Cahn number $\Cn$ is greater than the mesh width $h$ in
these studied meshes. However, of interest is to also investigate if $\Cn >
h_\elem$ also provides bounds $C_\infty^n < 1$, as numerically observed in
Sec.~\ref{sec:qualitative}. \par

\begin{figure}[htbp]
\includegraphics[width=0.95\textwidth]{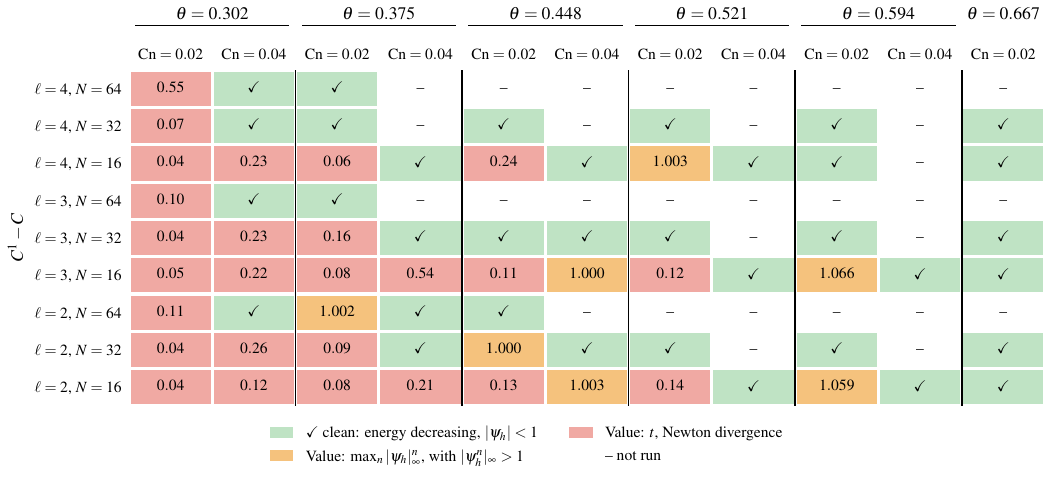}
\caption{Ex.~\ref{ex:squareC}: $C^1$-C with $T = 0.6$ on quads.}\label{fig:squareC1prev}
\end{figure}
\begin{figure}[htbp]
\includegraphics[width=0.95\textwidth]{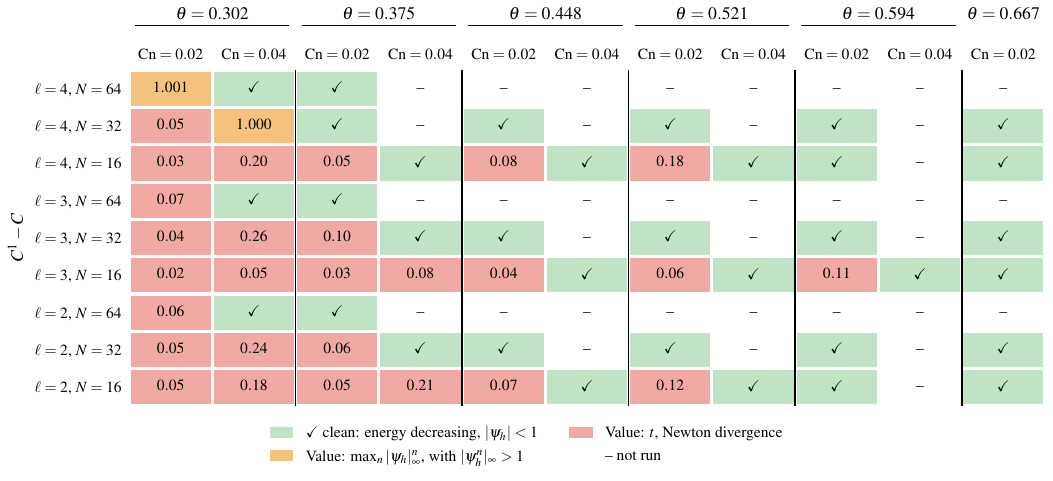}
\caption{Ex.~\ref{ex:squareC}: $C^1$-C with $T = 0.6$ on triangles.}\label{fig:squareC1prevTre}
\end{figure}
For Figs.~\ref{fig:squareC1prev} and~\ref{fig:squareC1prevTre} we first ran
 Ex.~\ref{ex:squareC} on $N \in \{16, 32\}$ with $\Cn = 0.02$, if the bounds
 were violated, i.e. $C_\infty^n \geq 1$ on the Newton solver failed to
 converge, we then also ran with $\Cn = 0.04$. If the $N = 32$ and $\Cn = 0.02$
 case failed, we also ran with $N = 64$ and $\Cn = 0.02$. Further, if that failued, then
 also case $N = 64$ with $\Cn = 0.04$. Overall, we get better convergence cases
 for triangles compared to quads, wherein cases where the quads reported Newton
 failure, the triangle case still finished and when overshoots occurred in quads
 the triangular grid still managed to recover it, except for $(N, \ell, \theta) = (16, 3,
 0.594)$.
\begin{figure}[htbp]
\centering
\includegraphics[width = 0.95\textwidth]{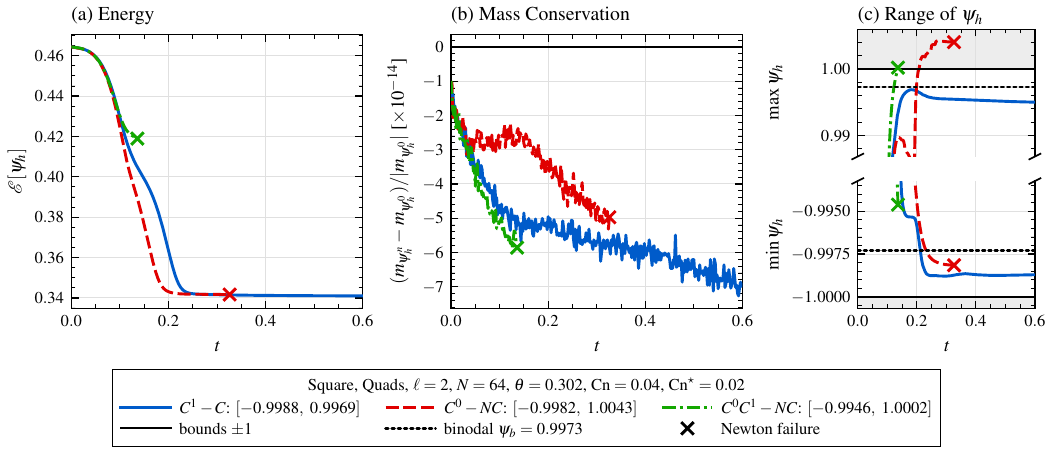}
\caption{Ex.~\ref{ex:squareC}: Comparison of $C^1$-C, $C^0C^1$-NC, and $C^0$-NC on quads with $\theta = 0.302$, $\Cn = 0.04$, $N = 64$, and $\ell = 2$.} \label{fig:compQuad}
\end{figure}
\begin{figure}[htbp]
\centering
\includegraphics[width = 0.95\textwidth]{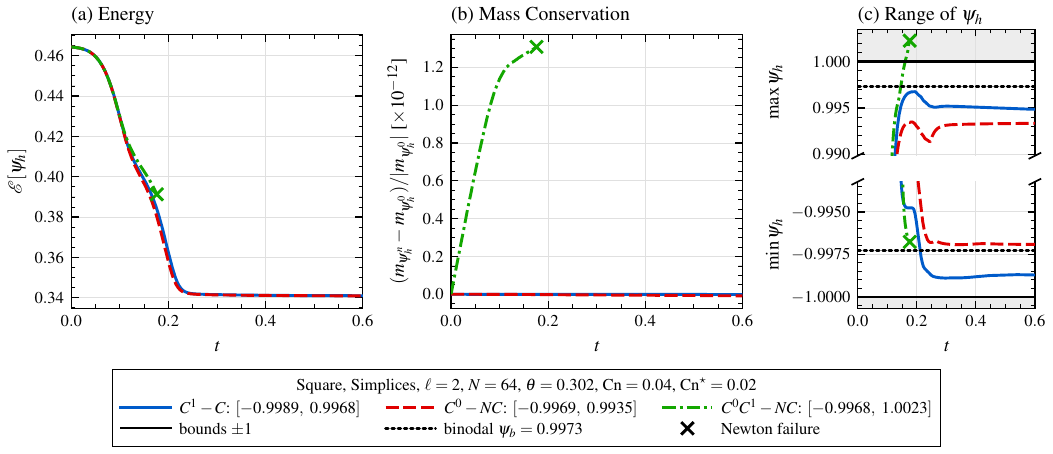}
\caption{Ex.~\ref{ex:squareC}: Comparison of $C^1$-C, $C^0C^1$-NC, and $C^0$-NC on triangles with $\theta = 0.302$, $\Cn = 0.04$, $N = 64$, and $\ell = 2$.} \label{fig:compTet}
\end{figure}
\subsubsection{Comparison to the non-conforming setting}
Following our results in Figs.~\ref{fig:squareC1prev}
and~\ref{fig:squareC1prevTre} we also compared the results on the non-conforming
spaces highlighted in Remark.~\ref{rem:C0NC} and~\ref{rem:C0C1nc}, on the lowest
$\theta$-level for the lowest $\ell$-level, thus using $(N, \ell, \theta) = (64,
2, 0.302)$. Of interest is to find that the $C^0C^1$-NC space failed for both
examples, however, the $C^0$-NC Morley element gave desirable results. We leave
it as an open question why this happens. This is of interest since the
degenerate mobility could be characterized as a singularly perturbed problem, as
was studied in~\cite{Dedner:2020}, however we hypothesise that the $m_h$ and
$a_{2,h}$ terms counteract issues observed therein.
\section{Conclusions}\label{sec:conclusions} We have derived a primal weak
formulation of the Cahn--Hilliard equation with degenerate mobility and
logarithmic potential that only requires $H^2$-regularity of the phase field,
and discretized it with $C^1$-conforming virtual element spaces of arbitrary
order on general polygonal meshes. Under a uniform $L^\infty$-bound on the
discrete solution, the discrete forms are bounded uniformly in $h$, the
fourth-order form is stable, a G\aa rding-type inequality holds after time
discretization, and the forms are Lipschitz continuous in the nonlinear
coefficients. The fully discrete scheme with convex splitting conserves mass
exactly. Numerically, we observe the expected convergence rates for $\ell \geq
2$ on quadrilateral, triangular and Voronoi meshes, monotonically decreasing
energy, and discrete solutions that stay within $(-1,1)$ when $\Cn \geq h$ and
$\theta \geq 0.3$. However, we note that the energy dissipation and
bound-preservation is not unconditional and there are counter-examples which may
be constructed.

Open questions are the existence and uniqueness of discrete solutions for the
full nonlinear scheme, a discrete energy inequality and maximum principle, and
error estimates, which require additional regularity. Since the formulation is
stated in terms of Hessian forms, it is also a natural starting point for
Morley-type NC spaces and for Navier--Stokes--Cahn--Hilliard models in the
Korteweg formulation, where $H^2$-regularity of the phase field is needed. We
also note that further research need be also for the non-conforming setting for
the degenerate mobility and logarithmic setting, as these may also be fruitful
for further generalizations.
\section{AI statement}
The main author of this work utilized Claude code in helping to schedule and run
the code implementation and parameter studies, and to help with grammatical
and spelling corrections in the manuscript. These results have later been reviewed and
verified.
\bibliographystyle{elsarticle-num}
\bibliography{refs}
\end{document}